\documentclass[11pt,a4paper]{article}
\usepackage[utf8]{inputenc}
\usepackage[T1]{fontenc}
\usepackage{lmodern}
\usepackage{amsmath,amssymb,amsthm}
\usepackage[margin=26mm,top=25mm,bottom=25mm,headheight=14pt]{geometry}
\usepackage{microtype,xcolor,fancyhdr,mathtools}
\definecolor{navy}{HTML}{183248}
\definecolor{link}{HTML}{145B64}
\usepackage{authblk,titlesec,cite}

\allowdisplaybreaks[1]
\titleformat{\section}{\large\bfseries\color{navy}}{\thesection.}{.55em}{}
\titleformat{\subsection}{\normalsize\bfseries\color{navy}}{\thesubsection}{.6em}{}
\usepackage[colorlinks=true,linkcolor=link,citecolor=link,urlcolor=link,
  pdftitle={Phase transitions in 1D spin glass models with power law interactions with and without a random field},
  pdfsubject={Overlap order and sample fluctuations in long-range Ising spin glasses},
  pdfauthor={Silvio Franz}]{hyperref}
\newtheorem{theorem}{Theorem}
\newtheorem{lemma}[theorem]{Lemma}
\newtheorem{proposition}[theorem]{Proposition}
\theoremstyle{remark}

\newcommand{\E}{\mathbb E}

\newcommand{\R}{\mathbb R}
\newcommand{\G}{\mathcal G}

\newcommand{\dd}{\,\mathrm d}

\newcommand{\av}[1]{\mathbb E\langle #1\rangle}
\newcommand{\half}{\tfrac12}
\newcommand{\tr}{\operatorname{tr}}
\newcommand{\Var}{\operatorname{Var}}
\newcommand{\Cov}{\operatorname{Cov}}

\newcommand{\arx}[1]{\href{https://arxiv.org/abs/#1}{arXiv:#1}}
\newcommand{\doi}[1]{\href{https://doi.org/#1}{\nolinkurl{doi:#1}}}
\newcommand{\X}{\mathcal X}
\newcommand{\D}{\mathcal D}

\newcommand{\sech}{\operatorname{sech}}

\newcommand{\hi}{\mathrm{H}}
\newcommand{\lo}{\mathrm{L}}
\newcommand{\one}{\mathbf{1}}

\newcommand{\Gam}{\overline\Gamma}
\newcommand{\T}{\mathsf T}

\title{\vspace{-2.1em}\Large\bfseries Phase transitions
in 1D spin glass models with power law interactions with and without a random field}
\author[1,2]{Silvio Franz}
\affil[1]{Dipartimento di Matematica e Fisica ``Ennio De Giorgi'', Università del Salento, INFN Sez. Lecce and CNR Nanotec Lecce unit, Via per Arnesano, Lecce, 73100, Italy}
\affil[2]{Université Paris-Saclay, CNRS, LPTMS, 91405 Orsay, France}
\date{}
\begin{document}
\maketitle
\vspace{-2.4em}
\begin{abstract}
We study the overlap of two replicas in the Dyson hierarchy and the one-dimensional Kotliar--Anderson--Stein model with centered Gaussian bonds of variance exponent $\rho$. In zero field, for $1<\rho<2$, the mean squared overlap vanishes at high temperature in the thermodynamic limit and approaches one uniformly in volume as the temperature tends to zero. Fix any upper bound $F>0$ on the standard deviation of an independent centered Gaussian site field. For some $\eta(F)>0$ and all $1<\rho\le4/3+\eta(F)$, the overlap concentrates at high temperature and has strictly positive lower limiting variance at low positive temperature for each fixed field strength in $(0,F]$. Sample fluctuations of the Gibbs mean account asymptotically for one third of the total variance. We obtain the extension through $4/3$ by counting disagreements of three replicas across finitely many bands of scales. We also give a two-scale proof in weak fields below $4/3$ and a separate criterion for concentration in strong fields.
\end{abstract}

\section{Introduction}

How much can the overlap of two equilibrium configurations vary across a large sample? At zero field one can start with the squared overlap on a single site, which equals one, and follow its decrease as the observation region doubles. If the total decrease stays below one uniformly in the volume, the entire sample has spin-glass order. A magnetic field changes the question. Two replicas now agree on average even in a paramagnet, and a large squared overlap is compatible with concentration at a single value.

We consider the spin glass introduced by Franz, J\"org and Parisi \cite{FJP} on Dyson's hierarchy \cite{Dyson} and the power-law chain of Kotliar, Anderson and Stein (KAS) \cite{KAS}. The first geometry has nested disjoint blocks. The second has no preferred boundaries, and a cut across an interval removes interactions at every scale. We use all translates of each interval to obtain the same estimate in both geometries. The conclusions concern the original models without any added infinite-range perturbation.

The spatial question is related to overlap interfaces \cite{FJP} and to the locking of overlaps in weakly coupled systems \cite{FPR}. Franz and Toninelli used a comparison of local and global Gaussian interactions to study the pressure and local observables in the Kac limit \cite{FT,FTlocal}. Here the comparison is quantitative at each finite length, so its errors can be summed at a fixed decay exponent. Castellana, Barra and Guerra established a thermodynamic limit and pressure bounds for the hierarchical spin glass \cite{CBG}. Okuyama and Ohzeki \cite{OO} proved ordering on the Nishimori line, where the bond means and variances are related. We work with centered bonds.

The initial version of the present work was posted on Hexagon on 22 December 2026 \cite{HexagonV1}. Two days later, Okuyama and Ohzeki submitted a preprint to arXiv \cite{OO2026}, establishing the existence of a spin-glass phase in zero field for long-range models in arbitrary spatial dimensions. Their results overlap with part of our zero-field results for the one-dimensional KAS model, although the proof follows a different approach. The transition in a nonzero external field is not addressed in their work.

For the Sherrington--Kirkpatrick model \cite{SK}, de Almeida and Thouless \cite{AT} identified an instability of the replica-symmetric solution. In a centered Gaussian field, Chen \cite{Chen} proved that the resulting line separates replica symmetry from replica symmetry breaking in the Parisi variational problem. The question for spatial systems has been studied numerically in fully connected long-range chains \cite{KY}, in diluted chains \cite{KLY,LPRR} and on hierarchical lattices \cite{CP}. Angelini et al.\ \cite{APPR} study a long-range model at zero temperature by a loop expansion.

With $\sigma=\rho/2$ the exponent of the bond standard deviation, our zero-field range $1/2<\sigma<1$ coincides with the interval predicted in \cite{KAS}. In a field, $\sigma=2/3$ is the marginal value in the long-range analysis of Moore and Bray \cite{MB}. The interpretation of the corresponding six-dimensional calculation has been debated \cite{MB,PT}. Two strict inequalities in our first argument become incompatible at this value. A second argument uses the same configurations on several scales. It gives a transition at $\sigma=2/3$ and on a nonempty interval above it.

\subsection{Models and observables}\label{sec:models}
For $N$ Ising spins $\sigma_i\in\{-1,1\}$ write the Gibbs exponent as
\[
  \mathcal H_N(\sigma)=G_N(\sigma)+h\sum_{i=1}^N z_i\sigma_i,\qquad
  h=\beta H,\qquad x=h^2 .
\]
The inverse temperature $\beta$ is included in $G_N$. The physical field has standard deviation $H$ and zero mean. The $z_i$ and all the bond variables denoted by $g$ below are independent standard Gaussians. The quenched pressure per spin of an exponent $F$ is $p(F)=N^{-1}\E\log\sum_\sigma e^{F(\sigma)}$.

\paragraph{Dyson hierarchy.}
For $N=2^n$, $n\ge1$, let $\mathcal B_j$ be the partition into consecutive dyadic blocks of size $2^j$. With $r=2^{1-\rho}$ set
\begin{equation}\label{eq:dyson}
 G_N=\beta\sum_{j=1}^n\sqrt{\frac{(1-r)r^{j-1}}{2^j}}
     \sum_{B\in\mathcal B_j}\sum_{\substack{i<k\\i,k\in B}}g_{ik}^{j,B}\sigma_i\sigma_k .
\end{equation}
At each level every pair in the block receives a fresh bond, including pairs already coupled at earlier levels. The amplitude at level $j$ is a constant times $2^{-j\rho/2}$, as in the Gaussian hierarchy of \cite[Sec.~3]{FJP} and \cite[Definition~1]{CBG}.

\paragraph{Power-law chain (KAS).}
On $\mathbb Z/N\mathbb Z$ let $d_N(i,k)$ be the shorter arc distance and put
\begin{equation}\label{eq:kas}
 G_N=\beta\sqrt{A_\rho}\sum_{i<k}d_N(i,k)^{-\rho/2}g_{ik}\sigma_i\sigma_k,\qquad
 A_\rho=[2\zeta(\rho)+2-2^{-\rho}]^{-1}.
\end{equation}
We take $N\ge4$. This choice of $A_\rho$ bounds the total window weight by $\beta^2$. Any positive prefactor $A$ is obtained by replacing $\beta$ in the bond exponent by $\beta\sqrt{A/A_\rho}$ while keeping $h$ unchanged. In both models $\rho$ is the exponent of the \emph{variance}.

\paragraph{Two sources of fluctuations.}
For replicas drawn independently at fixed disorder write
\[
 R_{ab}=\frac1N\sum_i\sigma_i^a\sigma_i^b,\qquad
 R=R_{12},\qquad q_N=\av R,\qquad u_N=\av{R^2}.
\]
Thus $R$ is the spin overlap, often denoted by $q$. Brackets denote the Gibbs average and $\E$ the disorder average. We distinguish
\begin{equation}\label{eq:variance}
 V_N=u_N-q_N^2
   =\underbrace{\E\!\left[\langle R^2\rangle-\langle R\rangle^2\right]}_{T_N}
    +\underbrace{\E\!\left[\langle R\rangle^2\right]-q_N^2}_{D_N^{\rm dis}} .
\end{equation}
The first term measures thermal fluctuations. The second measures the sample dependence of the Gibbs mean itself. At zero field spin reversal gives $\langle R\rangle=0$ in every sample. For $h>0$, $q_N=N^{-1}\sum_i\E\langle \sigma_i\rangle^2$ is positive. We also use the connected spin-glass susceptibility
\begin{equation}\label{eq:chi}
 C_{ij}=\langle\sigma_i\sigma_j\rangle-\langle\sigma_i\rangle\langle\sigma_j\rangle,
 \qquad \chi_N=\frac1N\sum_{i,j}\E C_{ij}^2 .
\end{equation}

\subsection{Results}\label{sec:results}
All limits in volume are along dyadic sizes for Dyson and all integer sizes for KAS. Let
\[
 B_\rho=\begin{cases}
  1-2^{1-\rho} &\text{for Dyson},\\
  2^{1-\rho}A_\rho &\text{for KAS},
 \end{cases}
 \qquad
 C_\rho^{\,0}=\frac{16384}{\sqrt{B_\rho}\,(1-2^{-(2-\rho)/2})}.
\]

\begin{theorem}[Zero field]\label{th:zero}
Let $1<\rho<2$ and $h=0$. The limit $u_\rho(\beta,0)=\lim_{N\to\infty}u_N(\beta,0)$ exists for every $\beta\ge0$. At finite volume,
\[
 u_N(\beta,0)\le\frac{1}{N(1-\beta^2)}\quad(0\le\beta<1),
 \qquad
 1-u_N(\beta,0)\le\frac{C_\rho^{\,0}}{\beta}\quad(\beta>0).
\]
In particular $u_\rho(\beta,0)=0$ for $\beta<1$, whereas
$\lim_{\beta\to\infty}\inf_N u_N(\beta,0)=1$.
\end{theorem}

Consequently the first onset $\beta_*=\inf\{\beta\ge0:u_\rho(\beta,0)>0\}$ satisfies $1\le\beta_*\le C_\rho^{\,0}$. If there is a single transition, its temperature lies in $[1/C_\rho^{\,0},1]$ in the normalizations \eqref{eq:dyson} and \eqref{eq:kas}.

\begin{theorem}[Gaussian field]\label{th:field}
For $1<\rho<2$ and $\beta,h>0$, $V_N$ has a limit $V_\rho(\beta,h)$ jointly continuous in $\rho,\beta,h$. With $Z$ standard Gaussian, put $K(h)=\E\sech^4(hZ)$. If $\beta^2 K(h)<1$, then $V_N=O(N^{-1})$.

For each $1<\rho<4/3$ there exists $\beta_0(\rho)<\infty$ such that, for every fixed $\beta\ge\beta_0(\rho)$, there are $h_0,c>0$ with
\begin{equation}\label{eq:mainfield}
                 \inf_{0<h\le h_0} V_\rho(\beta,h)\ge c .
\end{equation}
At every fixed $h>0$ and $\beta>0$ the two terms in \eqref{eq:variance} satisfy
\begin{equation}\label{eq:thirds}
 \lim_{N\to\infty} D_N^{\rm dis}=\tfrac13 V_\rho(\beta,h),\qquad
 \lim_{N\to\infty} T_N=\tfrac23 V_\rho(\beta,h),\qquad
 \lim_{N\to\infty}\frac{\chi_N}{N}=\tfrac13 V_\rho(\beta,h).
\end{equation}
In particular the overlap fails to self-average even after Gibbs averaging in the interval \eqref{eq:mainfield}.
\end{theorem}

At fixed sufficiently large $\beta$, increasing $h$ takes the system from positive variance to concentration, since $K(h)\to0$. One may instead keep the physical field strength $H$ fixed and vary $\beta$. For this second question we can go beyond the range of \eqref{eq:mainfield}. We give a separate statement that requires no all-temperature limit.

\begin{theorem}[Fixed physical field]\label{th:fixed}
For every $F>0$ there is an $\eta(F)>0$ such that, for every
$1<\rho\le4/3+\eta(F)$, there exist $0<\beta_1<\beta_2<\infty$ with the following properties in both models. Fix $0<H\le F$ and put $h=\beta H$. Then
\begin{align}
 0<\beta<\beta_1&\quad\Longrightarrow\quad
      V_N\longrightarrow0,\qquad D_N^{\rm dis}\longrightarrow0 ,
 \label{eq:fixedhigh}\\
 \beta\ge\beta_2&\quad\Longrightarrow\quad
      \liminf_{N\to\infty}V_N>0,\qquad
      \liminf_{N\to\infty}D_N^{\rm dis}>0 .
 \label{eq:fixedlow}
\end{align}
In fact there are $c>0$ and $N_0$ such that, for $N\ge N_0$, $\beta\ge\beta_2$ and $0\le H\le F$,
\begin{equation}\label{eq:evenlow}
 4 V_N\ \ge\ \av{R^4}-u_N^2\ \ge\ c/\beta .
\end{equation}
\end{theorem}

The estimate for $R^2$ rules out concentration of the modulus of the overlap even at zero field in this range. The lower bound for $D_N^{\rm dis}$ requires a fixed \emph{nonzero} field. In the volume limits $\beta$ is always finite and fixed. Combining Theorem~\ref{th:fixed} with Section~\ref{sec:limits} and \eqref{eq:thirds} yields ordinary positive limits in \eqref{eq:fixedlow}. Neither uniqueness of the transition nor a pressure singularity is asserted.

\subsection{Two scales and a finite list of bands}\label{sec:strategy}
The main estimate at zero field bounds the mean square difference of an overlap on a region of length $L$ and the overlap on the whole sample by a constant times $\beta^{-1}L^{-(2-\rho)/2}$. The comparison works in a Gaussian field as well. In a field this tells us that distant regions agree on the overlap, but leaves open whether the common value fluctuates.

To test concentration we replace the bonds on lengths greater than $M$ by independent site fields of variance determined by one trial overlap. Put
\[
 \alpha=\rho-1,\qquad \gamma=\frac{2-\rho}{2},\qquad b=\frac{\rho}{2}=\alpha+\gamma .
\]
The removed variance per site is $t\asymp M^{-\alpha}$ at fixed $\beta$. The cost of the replacement at the physical mean overlap is bounded above by $tV_N/4+CM^{-b}$. If $V_N$ vanishes, a better trial must therefore gain more than the spatial error $CM^{-b}$.

We split the trial overlap into two nearby values. A second comparison, on a shorter scale $L$, forces a change in the conditional magnetizations when replicas share the extra field. Its integral gives
\[
             c L^{b-2}-\frac{C}{tL^2}
               \le \frac{t}{4} V_N+C M^{-b}.
\]
For $M\asymp L^s$, both errors are smaller than the gain precisely when
\begin{equation}\label{eq:range}
              \frac{2-b}{b}<s<\frac{b}{\alpha}.
\end{equation}
This interval is nonempty for $1<\rho<4/3$. We choose one large pair of scales, hold it fixed, and then pass to infinite volume. The identification of sample fluctuations in \eqref{eq:thirds} uses the physical Gaussian field in the overlap identities of Guerra \cite{G96} and Ghirlanda and Guerra \cite{GG}.

Section~\ref{sec:bands} proves Theorem~\ref{th:fixed} directly. It counts adjacent pairs on which the site overlaps differ. A single block admits many choices of these pairs. If a substantial gain is required on several scales, however, the same pair would have to belong to a sparsely occupied cell and a densely occupied larger cell repeatedly. Nestedness allows this change only once. The contradiction needs just a finite number of bands, chosen before the temperature and volume. This is what permits a strictly positive extension beyond $4/3$.

\section{Windows and a comparison of pressures}\label{sec:transfer}
For a length $j$ on the ring let $B_{i,j}$ range over all $N$ translated intervals. In the hierarchy $j$ is dyadic and each disjoint $j$-block occurs $j$ times in the list. Use independent copies of $X_B=|B|^{-1/2}\sum_{a<d\in B}g_{ad}\sigma_a\sigma_d+g_0/\sqrt2$ and write
\begin{equation}\label{eq:process}
 \X_j=j^{-1/2}\sum_{i=1}^N X_{B_{i,j}},\quad
 R_B=|B|^{-1}\sum_{i\in B}\sigma_i^1\sigma_i^2,\quad
 Q_j=N^{-1}\sum_i R_{B_{i,j}}^2 .
\end{equation}
The centered constants preserve the expected log partition function and give
$\E\X_j(\sigma^1)\X_j(\sigma^2)=NQ_j/2$ at fixed configurations. Each site belongs to $j$ windows, so the spatial mean overlap is $R$. Write $U_j=\av{Q_j}$, with the volume implicit. In particular $U_N=u_N$.

\paragraph{Exact decompositions.}
Up to those constants $G_N$ has the law of $\sum_j\sqrt{w_j}\X_j$ with independent processes. In the hierarchy $w_{2^k}=\beta^2(1-r)r^{k-1}$. On the ring put $f(d)=\beta^2 A_\rho d^{-\rho}$ and $D=\lfloor N/2\rfloor$. The nonzero weights are
\begin{align*}
 w_j&=j^2[f(j-1)-2f(j)+f(j+1)]\quad(2\le j<D),\\
 w_D&=D^2[f(D-1)-f(D)],\qquad w_N=N f(D).
\end{align*}
Indeed the pair variance of $\X_j$ at distance $d$ is
$[(j-d)_++(j-N+d)_+]/j^2$. The decomposition follows by telescoping second differences from $D$ down to $d$. In both models $\sum_jw_j\le\beta^2$. For the ring, the diagonal completion adds $2f(1)-f(2)$ to the off-diagonal row sum, by the same telescoping identity extended to $d=0$.

For the field argument we will use $G_{\le M}$, the sum restricted to windows of sizes at most $M$. For dyadic test scales $L,M$ with $16L\le M\le N/16$, write
\[
 t=t_{M,N}=\sum_{M<j\le N} w_j\asymp\beta^2 M^{-\alpha},
 \qquad \sum_{j>M}w_j j^{-\gamma}\le C_\rho\beta^2 M^{-b}.
\]
These estimates follow by summing geometric series or using $w_j\asymp\beta^2 j^{-\rho}$ for $2\le j<D$ and $w_D+w_N=O(\beta^2 N^{-\alpha})$. Constants may depend on fixed $\rho,\beta$ unless stated otherwise.

\begin{lemma}[Square-root window comparison]\label{lem:block}
Let $G$ have independent centered Gaussian bonds and site fields, with law invariant under cyclic shifts or tree automorphisms, respectively. For independent window processes, $p(F)=N^{-1}\E\log\sum_\sigma e^{F(\sigma)}$ and $\lambda>0$,
\begin{equation}\label{eq:comparison}
 0\le p(G+\sqrt\lambda\,\X_N)-p(G+\sqrt\lambda\,\X_L)
       \le 4096\sqrt{\lambda/L}.
\end{equation}
\end{lemma}
Appendix~\ref{sec:grid} proves this estimate. It combines Guerra's interpolation \cite{Guerra} with the optimized interpolation and one-sided averages of Aronow and Lopatto \cite[Secs.~2--4]{AL}. The two paths use the same $N$-spin base. The new ingredient needed here is a bound on the interpolation remainder in a specified window even when bonds connect it to the rest of the system.

\subsection{From pressure to spatial order}\label{sec:locking}
For $j<N$ let $k=\min(2j,N)$. The inequality $Q_j\ge Q_k$ holds configuration by configuration. For a doubling, let $R_1,R_2$ be the two half-window overlaps. The loss is the spatial average of
\[
  \frac{R_1^2+R_2^2}{2}-\left(\frac{R_1+R_2}{2}\right)^2
    =\frac{(R_1-R_2)^2}{4}.
\]
Pei's telescoping identity \cite[Lemma~12.12]{PeiReview} measures the loss of the absolute overlap on the hierarchy. The square has the advantage that its loss is a Gaussian variance derivative. It also bounds the total loss of the absolute overlap since $R^2\le |R|$. For $k=N$ use the identity between the spatial average of $R_B$ and $R$.

Extract an independent component $\sqrt v\,\X_k$ from the physical exponent. In the hierarchy with $j=2^l$ use the next level, so $v=\beta^2(1-r)r^l$. On the ring use $v=\beta^2 A_\rho k^{1-\rho}$. Indeed the variance of a pair in $\X_k$ is at most $1/k$ and vanishes at distances $d\ge k$. Its subtraction with weight $v$ leaves nonnegative pair variances. Including the site fields in the remainder $G$, we have in both cases
\[
             vj\ge \beta^2 B_\rho j^{2-\rho}.
\]
The remainder has the required spatial symmetries. Matching the pair variances off the diagonal preserves the full Gibbs law because the bonds are centered independent Gaussians. The Gaussian constants in \eqref{eq:process} have no effect on any Gibbs observable or on the expected pressure.

Let $p_\ell=p(G+\sqrt v\,\X_\ell)$ in this same remainder. Move a fraction $s$ of the extracted variance from length $k$ to length $j$ and write
\[
 g(s)=p\big(G+\sqrt{v(1-s)}\,\X_k+\sqrt{vs}\,\X'_j\big),
 \qquad 0\le s\le1,
\]
where the two processes are independent. For an independent Gaussian addition of covariance $K$ with variance multiplier $v$, the pressure derivative is
\[
 \frac{1}{2N}\av{K(\sigma^1,\sigma^1)-K(\sigma^1,\sigma^2)}.
\]
This follows by integrating by parts in the added coordinates, with the right derivative at zero obtained by continuity. Applying the formula to \eqref{eq:process} yields
$g'(0+)=-v(U_j-U_k)/4$. The joint variance concavity of Pei \cite[Theorem~1]{Pei}, proved here as the case $y=0$ of Lemma~\ref{lem:conc}, gives $g(1)\le g(0)+g'(0+)$. Hence
\begin{equation}\label{eq:bridge}
 0\le\frac v4(U_j-U_k)\le p_k-p_j\le p_N-p_j\le4096\sqrt{v/j}.
\end{equation}
The penultimate inequality follows from $Q_k\ge R^2$ by Gaussian interpolation. Thus the pressure estimate passes to the overlap with its full exponent. The physical law in $U_j$ and $U_k$ is the one at $s=0$, even though the extracted component changes at the next step.

Doubling from $j$ to $N$, with at most one shortened final step, gives
\begin{equation}\label{eq:lock}
 0\le U_j-u_N=\av{(R_B-R)^2}\le\frac{C_\rho^{\,0}}{\beta}\,j^{-\gamma},
 \qquad |B|=j .
\end{equation}
For the equality, average the square over windows, use the spatial mean identity and invoke transitivity. For the upper bound sum the geometric series with ratio $2^{-\gamma}$. At $j=1$ the left-hand moment $U_1$ is one. This proves the low-temperature bound of Theorem~\ref{th:zero}, in fact for every $h\ge0$.

We will also need the single doubling estimate in $G_{\le M}$ for $j\le M/8$, $M\le N/16$. In the hierarchy the level $2j$ remains present. On the ring, when $1\le d<2j$, the windows of sizes $2d\le k'\le3d$ are retained. Their contribution is at least $c_\rho\beta^2d^{-\rho}$ by the displayed second differences and the pair-counting formula. We can therefore extract $v\ge c_\rho\beta^2j^{-\alpha}$ in the $2j$ direction from the truncated model too.

\section{Susceptibility and the thermodynamic limit}\label{sec:limits}

\subsection{A bound at high temperature or strong field}
The following estimate uses only the row sums of the pair variances. For either normalization their off-diagonal sum at each site is at most $\beta^2$. The covariance matrix $C$ in \eqref{eq:chi} is computed at fixed disorder.

\begin{proposition}\label{prop:high}
If $\beta^2 K(h)<1$, then
\[
                \chi_N\le\frac{K(h)}{1-\beta^2 K(h)} .
\]
In zero field $Nu_N=\chi_N$. At any field $V_N\le 5\chi_N/N$.
\end{proposition}
\begin{proof}
Allow induced subsystems with arbitrary deterministic shifts $a_i$ of the site fields. Write $J_{ik}$ for the combined bonds in the exponent. On removing site $i$, the two conditional systems have the remaining fields shifted by $\pm J_{ik}$. Denote their partition functions by $Z_\pm$ and their magnetizations by $m_j^\pm$, and set $d_i=\frac12\log(Z_+/Z_-)$. Direct conditioning gives
\[
  C_{ii}=\sech^2(hz_i+a_i+d_i),\qquad
  C_{ij}=C_{ii}\,\frac{m_j^+-m_j^-}{2}\quad(j\ne i).
\]
Integrating $z_i$ bounds the squared prefactor by $K(h)$ because every nonempty superlevel set of $\sech^4$ is a centered interval and the Gaussian density is symmetric decreasing. This holds also for $h=0$.

With the remaining disorder fixed, $(m_j^+-m_j^-)/2$ is odd in the incident Gaussian row. Its derivative in $J_{ik}$ is $(C_{jk}^++C_{jk}^-)/2$. The Gaussian Poincar\'e inequality \cite{BLM} in this row alone, followed by convexity of the square, bounds its mean square by
\[
 \sum_{k\ne i}\E J_{ik}^2\,
       \frac{\E[(C_{jk}^+)^2]+\E[(C_{jk}^-)^2]}{2}
\]
after all remaining randomness is averaged. Let $B_n$ be the supremum of $\sum_j\E C_{ij}^2$ over sites, shifts and induced systems of at most $n$ spins. Conditioning on the row in the two covariance terms produces admissible deterministic shifts in a smaller system. Summing over $j$ yields
$B_n\le K(h)(1+\beta^2 B_{n-1})$ with $B_0=0$.

At zero field in the original system, $C_{ij}=\langle\sigma_i\sigma_j\rangle$ and the identity follows by independence of replicas. The last bound is \eqref{eq:physicalBL} below applied to the full volume. Its proof uses neither the susceptibility estimate nor the thermodynamic limit.
\end{proof}

\subsection{Fixed-window limits}
We give the argument because the comparison in a field will temporarily require dyadic ring sizes. For any fixed allowed length $m\ge2$ perturb the physical pair variances by $\theta$ times those of $\X_m$. The extraction used in Section~\ref{sec:locking} gives a component of size $v_0\ge c_\rho\beta^2m^{-\alpha}$, independent of $N\ge m$. In the hierarchy use level $\log_2 m$. The perturbation is allowed for $|\theta|<v_0/2$. Its pressure derivative at zero is $(1-U_m)/4$. A derivative in the uniform site variance $x$ is $(1-q_N)/2$.

At every such fixed perturbation the per-spin pressure converges. In the hierarchy, after level $\log_2 m$, the pressure at the next level is that of two independent copies plus a nonnegative increment at most one quarter of the new level weight. These increments are summable. On the ring, first consider an open chain with variances $f(d)+\theta(m-d)_+/m^2$. Its expected log partition function is superadditive in the number of sites, since adding independent bonds has nonnegative variance derivative. Summability bounds it above by a linear function of the volume. Closing the ring, for $N\ge2m$, costs at most
\[
       \frac{C}{N}\sum_{d\le N/2}d\big[f(d)+|\theta|(m-d)_+/m^2\big]=o(1)
\]
per site. Indeed at most $d$ pairs acquire the shorter distance $d$ across the cut, and a single pair derivative has absolute value at most $1/(2N)$. Both arguments allow any fixed site variance.

Write $P(v)$ for the pressure as a function of one positive variance scale $v$ multiplying a fixed Gaussian process. Concavity in $v$ and convexity in $\sqrt v$ imply
\[
                 0\le -P''(v)\le P'(v)/(2v).
\]
Apply this first to $v_0+\theta$ and then, at $h>0$, to the site variance. The first derivatives are bounded by $1/4$ and $1/2$, respectively. Thus the secant errors at the point in question are $O(|\theta|)$ uniformly in $N$. Taking $N\to\infty$ in difference quotients before letting the step tend to zero proves convergence of $U_m$ and, for $h>0$, of $q_N$. For $m=1$ the moment is one, and at $h=0$ the mean overlap vanishes. The estimate \eqref{eq:lock} makes $u_N$ a Cauchy sequence by first taking $m$ large. This proves the remaining limit in Theorem~\ref{th:zero} for $\beta>0$. At $\beta=0$ and zero field the spins are independent.

\subsection{Continuity at positive field}
On any compact box in $\beta,h>0$, $1<\rho<2$, the pressures at a fixed window perturbation are equicontinuous in the three parameters. Indeed their pair-variance derivatives are bounded by $1/(2N)$. The row sums of the absolute parameter derivatives of the variance profile are uniformly bounded. For the $\rho$ derivative the series to sum are bounded by constant multiples of $\sum_{d\ge1}d^{-\rho}(1+\log d)$ on the ring and $\sum_{k\ge1}k r^{k-1}$ in the hierarchy. The site variances are smooth. For fixed $m$ the extraction size can be chosen uniformly positive on the box. Hence the limiting difference quotients are continuous there and converge uniformly as their step tends to zero. This proves continuity of the limits of $U_m$ and $q_N$. Finally \eqref{eq:lock} tends to zero uniformly on this box as $m\to\infty$. The limit of $V_N$ is consequently continuous at every positive field. We have made no continuity assumption at zero field.

\section{Replacing bonds by random fields}\label{sec:trial}
\subsection{A single trial overlap}
It is useful to allow the removed windows to cover sites unequally. Write the covariance of the removed Gaussian part at two configurations as
\[
 \frac12\sum_B \lambda_B |B| R_B^2,\qquad
 t_i=\sum_{B\ni i}\lambda_B,\qquad
 \tau=N^{-1}\sum_i t_i=N^{-1}\sum_B\lambda_B |B|.
\]
For a single copy in \eqref{eq:process}, $\lambda_B=w_j/j$. Let $P$ be the pressure before removal at site variance $x$ and $P_{\rm rem}(\boldsymbol v)$ the pressure of the remaining bonds with site variances $\boldsymbol v$. For $0\le q\le1$ define the replica-symmetric trial and its gap by
\[
 \Phi(q)=P_{\rm rem}((x+t_i q)_i)+\frac{\tau}{4}(1-q)^2,\qquad
 D(q)=\Phi(q)-P .
\]
Replace a fraction $s$ of the removed covariance by the corresponding site variances $s t_i q$ and add $s\tau(1-q)^2/4$. Gaussian integration by parts gives derivative
$(4N)^{-1}\sum_B\lambda_B|B|\E\langle(R_B-q)^2\rangle_s$. Integrating this nonnegative derivative and using the upper tangent at zero from \cite[Theorem~1]{Pei} gives
\begin{equation}\label{eq:tangent}
  0\le D(q)\le \frac1{4N}\sum_B\lambda_B|B|\av{(R_B-q)^2}.
\end{equation}
For the uniform removal of all windows with $j>M$ the loads equal $t_{M,N}$. Denote the gap by $D_{M,N}(x,q)$. At $q=q_N$, the moment in \eqref{eq:tangent} is $V_N+U_j-u_N$. Hence \eqref{eq:lock} and the tail estimate give
\begin{equation}\label{eq:outerupper}
 D_{M,N}(x,q_N)\le \frac14 t_{M,N} V_N+C M^{-b}.
\end{equation}

\subsection{A two-point trial}\label{sec:two}
We use a two-point Parisi order parameter \cite{Parisi}. We state the form of Guerra's bound \cite{Guerra} used twice below. Choose $0\le q_-\le q_+\le1$ with masses $a,1-a$, $0<a<1$. On the remaining bonds put common independent Gaussian fields of variances $x+t_i q_-$ and auxiliary fields $\sqrt{t_i(q_+-q_-)}Y_i$. If $Z$ is this partition function, then
\begin{equation}\label{eq:two}
 P\le \frac1{aN}\E\log\E_Y Z^a+
       \frac{\tau}4\big[(1-q_+)^2-a(q_+^2-q_-^2)\big].
\end{equation}
For completeness, restore a fraction $s$ of the removed bonds in variance, multiply the two added variances by $1-s$ while keeping $x$ fixed, and multiply the correction by $1-s$. Given the common disorder, draw $Y$ with density proportional to $Z^a$ relative to its Gaussian law. The high pair shares $Y$ and the low pair uses two conditionally independent draws of $Y$. Both draw spins independently given their fields. Differentiating the interpolated right side gives
\[
 -\frac1{4N}\sum_B\lambda_B|B|\left[
 (1-a)\E(R_{B,\hi}-q_+)^2+a\E(R_{B,\lo}-q_-)^2\right].
\]
Indeed a quenched Gaussian variance derivative for a spin product $X$ is
$[1-(1-a)\E_{\hi}(X^1X^2)-a\E_{\lo}(X^1X^2)]/(2N)$, where the subscripts label the two sampling rules. For an auxiliary field variance the last term is absent. Summing and completing the squares gives the displayed derivative. At $s=1$ the result is $P$. The derivation allows position-dependent $t_i$.

\section{Concavity and response in a tilted Gaussian field}\label{sec:tilt}
For any Gaussian base considered below include quenched site fields of variance $x$ and an extra uniform variance $y$ in an auxiliary field. With $a=1/2$ put
\[
  f(g,Y)=\log Z(g,\sqrt y\,Y),\quad F(g)=a^{-1}\log\E_Y e^{af(g,Y)},
   \qquad \Psi(x,y)=N^{-1}\E_g F(g).
\]
Here $g$ denotes all standard Gaussian coordinates of the quenched disorder, including those of the field with variance $x$. We use the high and low sampling rules of Section~\ref{sec:two}. In particular $Y$ has the tilted law given $g$. If $P(x)$ is the ordinary pressure of this base, then $0\le\Psi(x,y)-P(x)\le y/2$, by the auxiliary derivative formula.

Let $m_{\hi}, C_{\hi}$ denote the spin mean and covariance given $(g,Y)$, and $m_{\lo}, C_{\lo}$ the corresponding objects given $g$ alone. Define
\begin{align*}
 \Gamma_i&=N^{-1}\E|m_i|^2 \quad(i=\hi,\lo),\qquad
 \Gam=\tfrac12(\Gamma_{\hi}+\Gamma_{\lo}),\\
 \Delta&=\Gamma_{\hi}-\Gamma_{\lo}
          =N^{-1}\E|m_{\hi}-m_{\lo}|^2,\\
 U_j^*&=\tfrac12\E(R_{B,\hi}^2+R_{B,\lo}^2),\qquad W_j=U_j^*-\Gam^2
                      \qquad (|B|=j).
\end{align*}
The pressure definition and concavity also allow nonuniform quenched site variances. We use $U_j^*,W_j$ only on transitive systems, where all windows of a given size have the same averaged moments. The two pair means are $\Gamma_{\hi}$ and $\Gamma_{\lo}$.

\begin{lemma}[Concavity at fixed $y$]\label{lem:conc}
$\Psi$ is jointly concave in the quenched Gaussian variances, holding $y$ fixed. Consequently the tangent bound in \eqref{eq:tangent} holds for $\Psi$ with the equal mixture of the two pair laws on the right. The ordinary case is $y=0$.
\end{lemma}
\begin{proof}
For $y=0$ this is Pei's theorem \cite[Theorem~1]{Pei}. We give the proof for arbitrary $y$ because the distribution of the auxiliary field changes when a quenched variance changes. Write the quenched exponent as $\sum_e b_e g_e X_e(s)$ for spin products $X_e$, including single spins. Each $g_e$ is standard normal and the coordinates are independent. In an amplitude direction $d$, put $A(s)=\sum_e d_e g_e X_e(s)$. The second derivative of $N\Psi$ is the average, with weights $1-a,a$, of $\E(A(s)-A(s'))^2/2$ for the high and low pairs. Indeed the second derivative of $F$ at fixed $g$ is the tilted mean of the conditional variance of $A$ plus $a$ times the tilted variance of its conditional mean. The total variance formula gives the stated mixture.

Condition on $s,s'$. Beyond the reference Gaussian quadratic and the negative linear spin exponents, the conditional negative log densities are respectively
\[
 (2-a)f(g,Y)+a F(g),\qquad
 (1-a)[f(g,Y)+f(g,Y')]+2a F(g).
\]
Both additions are convex by H\"older's inequality. For $\eta_i=s_i s'_i$, multiply each $g_e$ by $X_e(s)X_e(s')$ and multiply all auxiliary field coordinates by the corresponding $\eta_i$. For the low pair also swap $Y,Y'$. The transformation preserves the conditional density and negates $A(s)-A(s')$. Thus the conditional mean is zero. In either sampling rule the conditional potential has Hessian at least the identity. The squared gradient of the difference in the full Gaussian space is $\sum_e d_e^2[X_e(s)-X_e(s')]^2$. The Brascamp--Lieb inequality \cite{BL}, in the form of \cite[Proposition~10.1]{SW}, bounds the second derivative by $\sum_e d_e^2 c_e$, where $c_e=1-\E_{\rm mix} X_e(s)X_e(s')$ and the mixture includes all averages.

Integration by parts gives $\partial_{b_e}(N\Psi)=b_e c_e$. In variables $v_e=b_e^2$, the amplitude Hessian is $\operatorname{diag}(c_e)+4\operatorname{diag}(b)\nabla_v^2(N\Psi)\operatorname{diag}(b)$. This proves concavity. For a segment on the closed orthant, first add a positive common offset to every variance. The pressure and the coefficients $c_e$ are continuous down to zero by dominated convergence. Integrate the derivative along the shifted segment and remove the offset. Since $|c_e|\le2$, this proves the formula $\partial_{v_e}\Psi=c_e/(2N)$ with the appropriate one-sided derivatives, as well as the supporting inequality on every face. All differentiations here are at finite volume with bounded spin features and Gaussian exponential moments.
\end{proof}

\subsection{Two estimates on a window}
For the rest of this section we use a transitive system, before any cut that might break the symmetry of its windows. In particular $\E|m_{\hi,B}-m_{\lo,B}|^2=j\Delta$ for every window $B$ of size $j$. For $i=\hi,\lo$ we have
\begin{equation}\label{eq:BLuse}
 \Var(R_{B,i})\le 9j^{-2}\E\tr C_{i,B}^2 .
\end{equation}
Indeed, for a single terminal spin configuration $S$, set $Y_i'=(S_B\cdot m_{i,B}-|m_{i,B}|^2/2)/j$. The projected variance estimate \eqref{eq:BL} in the appendix with the single selected node of mass $1/2$ gives $\Var Y_i'\le 2j^{-2}\E\tr C_{i,B}^2$. Explicitly, take $J=1$, $\mu_0=\mu_1=1/2$, $t=0$, $\lambda=y$, and set the weight $k$ equal to two at the selected node and zero at the other. The proof of \eqref{eq:BL} holds on any grid, regardless of the mesh condition used in the optimization estimates. The Hessians entering \eqref{eq:BL} are $C_{\hi}$ and $\E[C_{\hi}\mid g]+\tfrac12\Cov(m_{\hi}\mid g)\preceq C_{\lo}$, respectively. This use of \eqref{eq:BL} requires no optimizing property. The case $y=0$ follows by continuity. Conditional independence gives $\Var(R_{B,i})\le j^{-2}\E\tr C_{i,B}^2+4\Var Y_i'$. In the ordinary case one terminal node of mass one gives the sharper factor five. Write $C_B$ for the restriction of \eqref{eq:chi} to the window. Expanding the conditional second moment as in Appendix~\ref{sec:finish} gives
\begin{equation}\label{eq:physicalBL}
 j^{-2}\E\tr C_B^2\le\E\Var_{\rm Gibbs}(R_B)
 \le U_j-q_N^2\le 5j^{-2}\E\tr C_B^2.
\end{equation}

\begin{lemma}[Response to the extra field]\label{lem:response}
For every allowed window size $j$ and $y>0$,
\begin{equation}\label{eq:response}
                 W_j\le C\big(1+(yj)^{-1}\big)\Delta .
\end{equation}
\end{lemma}
\begin{proof}
Fix $g$ and all $Y$ outside $B$. The density of the remaining $Y_B$ is proportional to $e^{-V}$ with $V=|Y_B|^2/2-af(g,Y)$ and $\nabla^2 V=I-a y C_{\hi,B}\preceq I$. Denote conditional expectation by $E$ and let $\mathcal L$ be the associated operator $\Delta_{Y_B}-\nabla V\cdot\nabla$. Write $m=m_{\hi,B}$ and $C_B=C_{\hi,B}$ in this calculation. Then
\[
 D=E\|\nabla m\|_F^2=y E\tr C_B^2,\qquad
 E|\mathcal Lm|^2
 \le D+y^2 E\sum_{i,k,l\in B}\kappa_{ikl}^2
 \le (1+4yj)D .
\]
The first inequality follows by integration by parts twice, using
$E(\mathcal L f_0)^2=E\|\nabla^2 f_0\|_F^2+E[\nabla f_0^\T(\nabla^2V)\nabla f_0]$ componentwise. The second derivatives of $m$ are $y$ times the third centered spin moments $\kappa_{ikl}$. For two conditionally independent centered spin vectors $X,X'$ restricted to $B$,
\[
 \sum\kappa_{ikl}^2=\langle(X\cdot X')^3\rangle
 \le4j\langle(X\cdot X')^2\rangle=4j\tr C_B^2 .
\]
The integration by parts is justified by Gaussian tails at fixed volume. Only an upper Hessian bound is used. Since $D=-E[(m-Em)\cdot\mathcal Lm]$, Cauchy--Schwarz gives $E|m-Em|^2\ge D/(1+4yj)$. Average the conditioning and use total variance to obtain
\[
            j\Delta\ge \frac{y}{1+4yj}\E\tr C_{\hi,B}^2.
\]
Also $C_{\lo,B}=\E[C_{\hi,B}\mid g]+\Cov(m_{\hi,B}\mid g)$. The second summand has trace at most $j$ and expected trace $j\Delta$. Thus $\E\tr C_{\lo,B}^2\le2\E\tr C_{\hi,B}^2+2j^2\Delta$. Now use \eqref{eq:BLuse} and the between-pair contribution $\Delta^2/4$ to $W_j$.
\end{proof}

\subsection{Control below the truncation scale}\label{sec:short}
Use the tilted law on $G_{\le M}$ with $16L\le M\le N/16$ and $0\le y\le1/L$. For $j\le L$ the extraction of a $2j$-component in Section~\ref{sec:transfer} applies. The derivative for the same variance transfer at the tilted law is $-v(U_j^*-U_{2j}^*)/4$. Its tilted pressure drop differs from the ordinary one by at most $y/2$. Consequently
\begin{equation}\label{eq:tiltstep}
 0\le U_j^*-U_{2j}^*\le C_\rho\big(\beta^{-1}j^{-\gamma}
                                +\beta^{-2} y j^\alpha\big).
\end{equation}
Summing from $1$ to $L$ yields $U_L^*\ge 1-C_\rho/\beta-C_\rho\beta^{-2} y L^\alpha$. Henceforth take $\beta$ large enough that $U_L^*\ge3/4$ for all large $L$, uniformly in $x$ and $0\le y\le1/L$. This choice can be made uniformly on compact subintervals of $1<\rho<2$.

In particular, if $\Gam<1/2$, \eqref{eq:response} already implies $\Delta\ge c y L$ for $0<y\le1/L$. The case $\Gam\ge1/2$ requires a further test.

\section{Forcing a response on the shorter scale}\label{sec:seed}
Here we derive the initial lower bound for $\Delta$. We first give a comparison valid without translation invariance inside an individual block.

\begin{lemma}[Independent blocks after removal]\label{lem:inner}
Suppose removing a family of windows leaves independent, identically distributed blocks of $L$ spins. Assume the load $t_i$ repeats from block to block, the retained bonds respect global spin reversal, and the quenched fields are independent centered Gaussians of variance $x$. There are numerical $c,\eta>0$ such that if $x\le\eta\tau$, $L\tau\ge1$ and $1/2\le q\le1$, then
\[
                        D(q)\ge c\sqrt{\tau/L}.
\]
\end{lemma}
\begin{proof}
Put $r_q=(L\tau)^{-1}\sum_{i\in B}t_i\E m_i^2$ in one decoupled block at site variances $w_i=x+t_i q$. By Gaussian differentiation $\Phi'(q)=\tau(q-r_q)/2$. The upper tangent to the pressure part, tested at $r_q$, gives $\Phi(r_q)\le\Phi(q)-\tau(q-r_q)^2/4$. Since $\Phi(r_q)\ge P$, any fixed lower bound on $|q-r_q|$ gives the claim by $\tau\ge\sqrt{\tau/L}$. We may take $|q-r_q|$ smaller than an arbitrarily chosen fixed constant.

Take $q_-=0$, $q_+=q$ in \eqref{eq:two} with a small mass $a$ to be chosen. For the single-block log partition function $f$ in the fields $\sqrt x\,z_i+\sqrt{t_iq}\,Y_i$, the difference between this trial and $\Phi(q)$ is
\begin{equation}\label{eq:improve}
 \frac1{aL}\E\log\E_Y e^{a(f-\E_Y f)}-\frac{a\tau q^2}{4}.
\end{equation}
The factorization uses independent copies of $Y$ on the blocks. At fixed bonds $\E_z\Var_Y f$ is at most the variance over all fields. Write these as $\sqrt{w_i}Z_i$ with independent standard $Z_i$. Set
\[
 w=x+\tau q,\qquad
 R_*=\frac{\sum_i w_i\E m_i^2}{Lw},\qquad
 B_*=\frac{\sum_i w_i\E(m_i-\Pi_1 m_i)^2}{Lw}.
\]
Here $\Pi_1$ projects onto linear functions of $Z$ at fixed bonds. The function $f$ is even under simultaneous field reversal and $\partial_{Z_i}f=\sqrt{w_i}m_i$. For the degree-$k$ term $f_k$ in its Hermite expansion, orthogonality and the Hermite derivative formula give $\E_Z|\nabla f_k|^2=k\E_Z f_k^2$. Thus the degree-two part has variance equal to half its gradient energy, and all higher nonconstant terms contribute at most one quarter of their gradient energy. Therefore
\[
                  L^{-1}\E\Var_Y f\le w(R_*/2-B_*/4).
\]
Since $|\!m_i|\le1$ and each $\Pi_1m_i$ is centered Gaussian conditional on the bonds, Jensen's inequality gives $B_*\ge \E(\sqrt{R_*-B_*}\,|Z|-1)_+^2$ for a standard scalar Gaussian $Z$. Indeed $(\sqrt s |Z|-1)_+^2$ is convex and increasing in $s$. For $|q-r_q|$ and $x/\tau$ small enough, $R_*\ge1/4$. Either $B_*\ge1/8$ or the last expectation is bounded below by its positive value at $s=1/8$. Using $w R_*\le x+\tau q r_q$ and decreasing the two tolerances if necessary gives
\[
             (2L)^{-1}\E\Var_Y f-\tau q^2/4\le-c_0\tau .
\]
Finally $f$ is $\sqrt{L\tau q}$-Lipschitz in $Y$ at fixed $z$ and bonds. Gaussian concentration \cite{BLM} therefore gives $\E_Y\exp\{s(f-\E_Y f)/\sqrt{L\tau}\}\le e^{s^2/2}$ for every real $s$. Taylor expansion of the exponential through order two, with remainder at most $|v|^3 e^{|v|}/6$ at argument $v$, and $\log(1+s)\le s$, bound \eqref{eq:improve} by
$-c_0a\tau+C a^2 \tau^{3/2}\sqrt L$ for $a\sqrt{L\tau}\le1$. Take $a=c_1/\sqrt{L\tau}$ with $c_1>0$ sufficiently small.
\end{proof}

\subsection{Which windows to remove}
In $G_{\le M}$ partition the sites into consecutive $L$-blocks and remove exactly the copies of windows crossing a boundary. For this part take $N$ dyadic also on the ring. Denote the removed fraction at size $j$ by $f_{j,L}$. In the hierarchy it is $\one_{\{j>L\}}$. On the ring it is $\min(1,(j-1)/L)$ by counting starting points. The remaining systems are independent identical blocks. In the ring the site loads inside a block can vary. In either case
\[
                  \tau=\sum_{j\le M} w_j f_{j,L}\asymp\beta^2 L^{-\alpha}.
\]
For the ring, the sizes between $2L$ and $4L$ give the lower bound, and the terms below $L$ contribute at most $C\beta^2 L^{-1}\sum_{j<L}j^{1-\rho}$.

\begin{proposition}[Initial response]\label{prop:seed}
For dyadic $N$ in either geometry, on the transitive base $G_{\le M}$ with $M\ge16L$, for all large dyadic $L$, $0\le x\le d L^{-\alpha}$ and $0<y\le 1/L$,
\begin{equation}\label{eq:seed}
                            \Delta\ge c y L^b .
\end{equation}
Here $c,d>0$ are independent of the lengths and the volume. We take $M\le N/16$.
\end{proposition}
\begin{proof}
Section~\ref{sec:short} treats $\Gam<1/2$. Otherwise use the crossing-window removal with $q=\Gam$ and choose $d$ small enough for Lemma~\ref{lem:inner}. The ordinary gap is at least $cL^{-b}$. Replacing both pressures by their tilted versions at the same $y$ costs at most $y/2=o(L^{-b})$. Applying Lemma~\ref{lem:conc} at the original transitive tilted system gives
\begin{equation}\label{eq:weighted}
                cL^{-b}\le \frac14\sum_{j\le M}w_j f_{j,L} W_j .
\end{equation}
Only the tangent is evaluated in the transitive law. No invariance inside a cut block is required.

For $j\ge\varepsilon L$, \eqref{eq:response} gives $W_j\le C_\varepsilon\Delta/(yL)$. In the hierarchy this covers every removed size. In the ring, for $j<\varepsilon L$ double up to the first $j'\in[L,2L)$. By \eqref{eq:tiltstep},
\[
 W_j\le W_{j'}+C(j^{-\gamma}+y L^\alpha)
       \le C\Delta/(yL)+C j^{-\gamma}.
\]
Here $yL^\alpha\le L^{-2\gamma}\le j^{-\gamma}$. The cost of the last term after weighting is at most
\[
        C L^{-1}\sum_{j<\varepsilon L}j^{1-\rho-\gamma}
             \le C\varepsilon^\gamma L^{-b}.
\]
Choose $\varepsilon$ small enough to absorb this in \eqref{eq:weighted}. Then $c L^{-b}\le C\tau\Delta/(yL)$, which gives \eqref{eq:seed} since $1+\alpha-b=b$.
\end{proof}

\section{Splitting the outer trial overlap}\label{sec:split}
We now return to the physical system and remove all windows with $M<j\le N$ at once. The remaining system $G_{\le M}$ is transitive, including on the ring. It may have bonds across the $M$-block boundaries. Both mechanisms of removal are needed on the ring.

Put $t=t_{M,N}$. For a trial value $q$ take $a=1/2$ and $q_\pm=q\pm y/(2t)$ in \eqref{eq:two}, provided $0\le q_-\le q_+\le1$. The resulting upper bound on $p(\mathcal H_N)$, including the physical field, is
\[
  \mathcal T(y)=\Psi_{\le M}(x+tq-y/2,y)
        +\frac t4(1-q)^2-\frac y4+\frac{y^2}{16t} .
\]
Thus $\mathcal T(0)$ is the single-overlap trial. With $\Delta(y)$ evaluated at the indicated two variances, the derivative formulas
$\partial_x\Psi=(1-\Gam)/2$ and $\partial_y\Psi=(1-\Gamma_{\hi}/2)/2$ give
\begin{equation}\label{eq:split}
 \mathcal T'(y)=\tfrac18\big(y/t-\Delta(y)\big),\qquad
 D_{M,N}(x,q)\ge\frac18\int_0^{1/L}\big(\Delta(y)-y/t\big)\dd y .
\end{equation}
The second formula uses the upper bound $p(\mathcal H_N)\le\mathcal T(1/L)$ and assumes admissibility up to $1/L$. The symmetric displacement cancels the term involving the mean overlap in the derivative.

\subsection{Choice of scales and the physical trial}
Take $\beta$ large enough for Proposition~\ref{prop:seed} and for $u_N\ge3/4$ in \eqref{eq:lock}. Set $q=q_N$. If $q_N<1/2$ then $V_N\ge1/2$. For the other case we first bound $q_N$ away from one at this fixed $\beta$.

In the original system with $x\le1$, the cavity formula in Proposition~\ref{prop:high} gives
$\langle\sigma_i\rangle=\tanh(hz_i+d_i)$. Conditional on the remaining system, $d_i$ is odd in the incident Gaussian row and its derivative in $J_{ik}$ is $(m_k^++m_k^-)/2$. Hence $\E d_i^2\le\beta^2$ by Gaussian Poincar\'e. Since $z_i$ is independent of $d_i$, with probability at least $1/2$ we have $|hz_i+d_i|\le\sqrt{2(1+\beta^2)}$. Thus
\[
 q_N\le1-\kappa_\beta,\qquad
 \kappa_\beta=\tfrac12\sech^2\!\big(\sqrt{2(1+\beta^2)}\big)>0 .
\]

Take $1<\rho<4/3$. Choose $s$ as in \eqref{eq:range} and a dyadic $M\asymp L^s$. The condition for this choice is
\[
 b^2-\alpha(2-b)=\tfrac14(1-\alpha)(1-3\alpha)>0 .
\]
As $L$ increases, $s>1$ gives $t=o(L^{-\alpha})$ and $s\alpha<b$ gives $t L^b\to\infty$, uniformly in dyadic $N\ge16M$. In particular $Lt\to\infty$. For $1/2\le q_N\le1-\kappa_\beta$ and $0\le y\le1/L$ the two trial values are therefore admissible. For $0\le x\le d L^{-\alpha}/2$ we have
\[
        0\le x+tq_N-y/2\le d L^{-\alpha}.
\]
Applying Proposition~\ref{prop:seed} at this shifted variance and inserting its conclusion into \eqref{eq:split} gives
\begin{equation}\label{eq:gain}
 D_{M,N}(x,q_N)\ge \frac1{16L^2}\big(cL^b-1/t\big)\ge c' L^{b-2}.
\end{equation}
Combined with \eqref{eq:outerupper} this implies
\[
             \frac t4 V_N\ge c'L^{b-2}-C M^{-b}>0
\]
for all sufficiently large $L$, since $sb>2-b$. Fix one such $L$ and the corresponding $M$ \emph{before} sending $N$ to infinity. The right side is now a positive number independent of $N$, and $t\le\beta^2$. Together with the case $q_N<1/2$ this proves \eqref{eq:mainfield} with $h_0=\sqrt{d/2}\, L^{-\alpha/2}$. The volume limits established in Section~\ref{sec:limits} extend the result from dyadic rings to all ring sizes.

\section{Sample-to-sample fluctuations}\label{sec:fluct}
A positive $V_\rho$ alone allows the possibility that the thermal fluctuations exhaust the variance. To rule this out we use the identities for the first power of the overlap derived by Guerra \cite[Sec.~5]{G96} and generalized by Ghirlanda and Guerra \cite[Sec.~3]{GG}. Here the site field is part of the Hamiltonian. Concavity in its variance allows us to keep its amplitude fixed, with no averaging over field strengths and no exceptional positive values of $h$.

Write $\phi_N(h)=N^{-1}\log Z_N$ for the random pressure, $p_N(h)=\E\phi_N(h)$, and
\[
             X(\sigma)=N^{-1}\sum_i z_i\sigma_i,\qquad
             \phi_N'(h)=\langle X\rangle .
\]
Gaussian integration by parts gives $p_N'(h)=h(1-q_N)$. Convexity in $h$ and concavity in $h^2$ give
\begin{equation}\label{eq:curv}
 0\le p_N''(h)=N\E\Var_{\rm Gibbs}(X)
       \le p_N'(h)/h=1-q_N\le1,\qquad h>0 .
\end{equation}
Omitting the Gaussian constants, Poincar\'e's inequality and the bond row bound give $\Var\phi_N(v)\le(\beta^2/2+v^2)/N$. For $0<\delta<\min(1,h)$, the forward and backward secants of the sample pressure bound its derivative from above and below. Those of $p_N$ differ from $p_N'(h)$ by at most $\delta/2$ by \eqref{eq:curv}. Subtracting these deterministic secants yields
\[
 \E|\phi_N'(h)-p_N'(h)|\le
 \frac{\delta}{2}+\frac{4\sqrt{\beta^2/2+(h+1)^2}}{\delta\sqrt N}.
\]
Taking $\delta=N^{-1/4}$ for large $N$ and using \eqref{eq:curv} for the thermal term proves
$\epsilon_N:=\av{|X-p_N'(h)|}=O_{\beta,h}(N^{-1/4})$.

Let $F$ be any function of $n$ replicas with $|F|\le1$ and no explicit disorder dependence. Integrating by parts in the site fields gives
\[
 \av{F X(\sigma^1)}
   =h\,\av{F\bigg(1+\sum_{a=2}^n R_{1a}-n R_{1,n+1}\bigg)} .
\]
Replacing $X$ by $p_N'(h)$ on the left costs at most $\epsilon_N$. We obtain the linear Ghirlanda--Guerra identity with an explicit error,
\begin{equation}\label{eq:GG}
 \left|n\av{F R_{1,n+1}}-q_N\av F-\sum_{a=2}^n\av{F R_{1a}}\right|
       \le \epsilon_N/h .
\end{equation}
Put $A_N=\av{R_{12}R_{13}}$ and $B_N=\av{R_{14}R_{23}}=\E[\langle R\rangle^2]$. Applying \eqref{eq:GG} first to $(n,F)=(2,R_{12})$ and then to $(3,R_{23})$ gives
\[
   2A_N=u_N+q_N^2+e_2,\qquad
   3B_N=q_N^2+2A_N+e_3,\qquad |e_i|\le\epsilon_N/h .
\]
Consequently
\[
 \left|D_N^{\rm dis}-\frac{V_N}{3}\right|\le\frac{2\epsilon_N}{3h},
 \qquad T_N=V_N-D_N^{\rm dis},\qquad
 \frac{\chi_N}{N}=u_N-2A_N+B_N .
\]
The last equality follows by expanding the square in \eqref{eq:chi}. Passing to the limit proves \eqref{eq:thirds} and completes Theorem~\ref{th:field}. The order of limits matters. At $h=0$ the disorder variance of $\langle R\rangle$ vanishes identically by spin reversal, whereas at each sufficiently small fixed $h>0$ its thermodynamic limit is bounded away from zero in the low-temperature regime of \eqref{eq:mainfield}.

\section{Fixed physical fields and a finite list of bands}\label{sec:bands}
We prove Theorem~\ref{th:fixed}. The only input from the preceding comparisons is the spatial estimate \eqref{eq:lock}. We use $\E_*$ for joint expectation over the disorder and the Gibbs replicas and write
\[
 P_N=\Var_*(R^2)=\av{R^4}-u_N^2,\qquad
 W_N=D_N^{\rm dis},\qquad L_N=\chi_N/N .
\]
In particular $P_N\le4V_N$ because squaring is $2$-Lipschitz on $[-1,1]$. The three-replica argument below also appears in Sections~12--17 of the companion note \emph{Zero-field overlap fluctuations in the Dyson and KAS spin glasses}. We give the version using a single estimate for all occupancies.

\subsection{Activity on adjacent pairs}
Fix $1<\rho_0\le4/3$ and $F>0$. Work first with $\rho_0\le\rho\le3/2$, $\beta\ge1$, $0\le h\le\beta F$, and set $p=\beta^{-1}$. All constants in the low-temperature proof may depend on $\rho_0,F$, uniformly for both models. Write $b_e g_e$ for the bond on edge $e$ in the exponent, combining the independent levels in the hierarchy. For a block of $2k$ consecutive sites, aligned in the hierarchy and with $k$ dyadic, group successive sites into pairs $e_i=(l_i,r_i)$. Thus $c\beta\le b_{e_i}\le\beta$. For any edge joining two such pairs, $b_e\ge c\beta k^{-\rho/2}$ by \eqref{eq:dyson} and \eqref{eq:kas}.

Put $\tau_j^{ab}=\sigma_j^a\sigma_j^b$ and
\[
 x_i=\tfrac12(\tau_{l_i}^{12}-\tau_{r_i}^{12}),\qquad
 y_i=\tfrac12(\tau_{l_i}^{13}-\tau_{r_i}^{13}),\qquad
 z'_i=\tfrac12(\tau_{l_i}^{23}-\tau_{r_i}^{23}).
\]
Call a pair active when $x_i^2=1$. Its spin products in the first two replicas then have opposite signs. Write $S_e^a=\sigma_l^a\sigma_r^a$ for $e=(l,r)$ and let $\mathcal F_i$ contain all disorder except $g_{e_i}$. We claim
\begin{equation}\label{eq:pair-activity}
 \E_*[x_i^2\mid\mathcal F_i]\le C_0p,\qquad
 \E_* x_i^2\ge c p .
\end{equation}
Indeed, with the direct bond deleted, let $d_i$ be half the log ratio of partition functions constrained to $S_{e_i}=1$ and $-1$. Then $\langle x_i^2\rangle=\frac12\sech^2(b_{e_i}g_{e_i}+d_i)$. Integration in $g_{e_i}$ gives the upper bound uniformly in $d_i$. Flipping the remaining incident row at $l_i$, including the site field, changes the sign of $d_i$. Its derivatives with respect to the actual row coefficients are bounded by one. Conditional Gaussian Poincar\'e thus gives $\E d_i^2\le(1+F^2)\beta^2$. With probability at least $1/2$, $|d_i|\le C\beta$. On this event the interval $|b_{e_i}g_{e_i}+d_i|\le1$ has Gaussian mass at least $cp$, proving the claim.

\subsection{A lower bound from three replicas}\label{sec:three-gain}
Expand $x_i x_j=c_{ij}+\sum_e w_{ij,e}S_e^1S_e^2$ and set
\[
 Y_{ij}=\sum_e w_{ij,e}\,g_e S_e^1/b_e .
\]
For $i\ne j$ there are four cross edges with weights $\pm1/4$ and $c_{ij}=0$. For $i=j$ the constant is $1/2$ and the only weight is $-1/2$ on $e_i$. In both cases $\sum_e w_{ij,e}=-c_{ij}$. For any bounded test $f$ of the first two configurations with no explicit disorder dependence, differentiation of the two Gibbs factors gives
\begin{equation}\label{eq:tri-ibp}
 \E_* fY_{ij}=\E_* f(x_i x_j-2y_i y_j).
\end{equation}
Also $\E_* f x_i^2Y_{ii}=0$ if $f$ is invariant under exchange of these replicas.

Set $A=k^{-1}\sum_i x_i^2$, $B=k^{-1}\sum_i y_i^2$, $\mu=\E_* A$ and $\bar Y=k^{-1}\sum_iY_{ii}$. Two integrations by parts give
\[
 \Var_*(\bar Y)=\sum_i(2kb_{e_i})^{-2}
                 +2\E_* AB-\E_* A^2-\mu^2 .
\]
To see this, write $m_i=\langle S_{e_i}\rangle$ and $m_{ij}=\langle S_{e_i}S_{e_j}\rangle$. The mixed derivative of $m_{ij}$ in the two bond coefficients equals $1-m_i^2-m_j^2-m_{ij}^2+2m_i m_jm_{ij}$, also when $i=j$. Sum with weight $1/(4k^2)$ and use $\E_*\bar Y=-\mu$. By \eqref{eq:tri-ibp} and exchange cancellation,
\[
 2\E_*\!\left[A\, k^{-1}\sum_j(1-x_j^2)y_j^2\right]
 =-\E_* A\bar Y
 \ge \mu^2-\sum_i(2kb_{e_i})^{-2}\ge c p^2
\]
for $k\ge k_0$, using \eqref{eq:pair-activity}. Whenever $x_i^2(1-x_j^2)y_j^2=1$ the determinant $D_{ij}=x_i y_j-x_j y_i$ has square one. Hence $\E_* k^{-2}\sum_{ij}D_{ij}^2\ge cp^2$.

At each index zero or two of $x,y,z'$ are nonzero. If $D_{ij}\ne0$ and neither $x$ nor $y$ is active at both indices, then $z'$ is active at both and $(z'_i x_j-z'_j x_i)^2=D_{ij}^2=1$. Replica permutation therefore bounds $\E_*D_{ij}^2$ by $3\E_* x_i^2x_j^2D_{ij}^2$. Exchange cancellation in \eqref{eq:tri-ibp} gives $2\E_* x_i^2x_j^2 y_i^2=\E_* x_i^2x_j^2$ and likewise for $y_j^2$. Expanding the determinant and applying \eqref{eq:tri-ibp} to $f=x_i x_j$ now yields
\begin{equation}\label{eq:tri-gain}
 \E_*\sum_{i\ne j}x_i x_jY_{ij}
 =\E_*\sum_{i,j} x_i^2x_j^2 D_{ij}^2\ge g p^2 k^2
\end{equation}
for some $g>0$. The left side uses only cross edges in its explicit Gaussian factors.

\subsection{A common choice of pairs across a band}
Use a root of $n=2^{2t}$ adjacent pairs. For $t\le\ell\le2t$ partition this root into cells $B$ of $k_\ell=2^\ell$ pairs. Let $m_B=\sum_{i\in B}x_i^2$ and $m=\sum_{i=1}^n x_i^2$. Define
\[
 S_t=\sum_{\ell=t}^{2t} k_\ell^{-1}
          \sum_B\sum_{\substack{i,j\in B\\i\ne j}} x_i x_jY_{ij},
 \qquad
 W_t'=\sum_{\ell=t}^{2t} k_\ell^{\rho-2}\sum_B m_B^2 .
\]
If $2^t\ge k_0$, then $\E_* S_t\ge g p^2nt$ by \eqref{eq:tri-gain}. For each \emph{deterministic} label consisting of $x$ and the first spins on the active pairs, $S_t$ is centered Gaussian with variance at most $Cp^2 W_t'$. Indeed, a cross edge enters with successive geometric weights $1/k_\ell$. The square of their sum is at most four times the sum of their squares. The inverse amplitudes at each level are at most $Cp k_\ell^{\rho/2}$. These estimates apply before selecting a label by the Gibbs law.

Under the joint law, each active pair has opposite site overlaps. Thus $m_B/k_\ell\le1-|R_{2k_\ell}|$, where $R_{2k_\ell}$ is the overlap on the cell. By \eqref{eq:lock} and $1-u_N\le Cp$,
\[
 \E_*(m_B/k_\ell)^2
 \le 2\E_*(1-R^2)^2+2\E_*(R_{2k_\ell}-R)^2
 \le 2P_N+Cp^2+Cp k_\ell^{-\gamma}.
\]
Suppose at every level of this band that
\begin{equation}\label{eq:band-budget}
 P_N+p^2\le p k_\ell^{-\gamma},\qquad k_\ell^{\alpha-\gamma}\le 2 .
\end{equation}
Then $\E_* W_t'\le Cpn\sum_{\ell=t}^{2t}k_\ell^{\alpha-\gamma}\le Cpnt$.

\paragraph{Counting labels.}
Fix an integer $J\ge2$ and take $t$ a multiple of $J$ with $t\ge4J^2$. Subdivide the root into cells of $2^{t/J}$ pairs. Let $s$ count active pairs in cells of occupancy below $J$ if $m\ge J$, and put $s=0$ otherwise. Write $a=2/J$. For $m>0$ the logarithm of the number of labels at fixed $m,s$ is at most $C\mathcal C$, where
\[
 \mathcal C=
 \begin{cases}
 t(am+s),&m\ge J,\\
 2tm,&0<m<J .
 \end{cases}
\]
Indeed at most $m/J$ cells contain at least $J$ active pairs. Their addresses cost at most $2t$ bits each. List the occupied positions inside these cells at $t/J$ bits per position, with delimiters costing $O(m)$ bits. The remaining $s$ positions cost at most $2t$ bits each. The signs and spins require three further bits per active pair. For $m<J$ simply list all positions.

The fixed-label Gaussian bound and a union bound give a common random variable $M$ with $\E M^4\le C$ and $S_t^2\le Cp^2 M^2\mathcal C W_t'$ for every nonempty label. Indeed, the tail of the normalized maximum at sufficiently large $v$ is at most $\sum_{m\ge1}2(m+1)e^{-c v^2m}$, since $\mathcal C\ge m$. The maximum depends only on cross-edge normals, so \eqref{eq:pair-activity} yields $\E_* m(1+M^4)\le Cpn$.

\paragraph{The crossing count.}
For $0<m<J$, summing $m_B^2\le Jm_B$ over each level and using $\rho\le3/2$ gives $W_t'\le4Jm$. Consequently $2W_t'\le a t m$ in this case. For both ranges of $m$ we have
\[
 \mathcal C W_t'\le t(am+s)(W_t'+tm).
\]
The term $tm$ costs only a first moment. Using $0\le s\le m$ we obtain
\[
 (am+s)M^2\le 2a m(1+M^4)+a^{-1}s .
\]
Cauchy--Schwarz, including the empty label with zero score, gives under \eqref{eq:band-budget}
\[
 g^2p^4n^2t^2\le(\E_* S_t)^2
 \le C p^2t\,\E_*(W_t'+tm)
              \left( a p n+a^{-1}\E_*s\right)
 \le C p^3nt^2\left(a p n+a^{-1}\E_*s\right).
\]
The constants here are independent of $J,t$. Choose $J$ so large that $Ca<g^2/2$. Every such band must then have $\E_*s\ge c_1pn$ for some fixed $c_1>0$.

\subsection{A pair crosses the threshold at most once}
Take $r_*>C_0/c_1$ bands with indices $t_1,\ldots,t_{r_*}$ satisfying the above size and divisibility conditions and $t_{i+1}/J=2t_i$. Let $T=t_{r_*}$ and $n_*=2^{2T}$. In any volume with $N\ge2n_*$ use an aligned window of $2n_*$ sites. For band $i$, tile the window by roots of $2^{2t_i}$ pairs and sum their crossing counts. A counted pair lies in a cell with fewer than $J$ active pairs and a root with at least $J$. Its next cell contains that entire root. It can therefore be counted at most once across the list. The expected total is at most $C_0pn_*$ by \eqref{eq:pair-activity}, whereas \eqref{eq:band-budget} on all bands would require at least $r_* c_1pn_*$.

The list is now fixed independently of $\beta,N$ and of the choice of $\rho$ in the preliminary range. Set
\begin{equation}\label{eq:bandwidth}
 \eta_T=\min\{1/6,1/(3T)\},\qquad c_T=\tfrac12 n_*^{-1/2}.
\end{equation}
For $\rho_0\le\rho\le4/3+\eta_T$ and $k_\ell\le n_*$ we have $k_\ell^{\alpha-\gamma}\le2$ since $\alpha-\gamma=(3\rho-4)/2$. Also $k_\ell^{-\gamma}\ge n_*^{-1/2}$. If $p\le c_T$ then $P_N\le pc_T$ would imply both conditions in \eqref{eq:band-budget}, a contradiction. This proves \eqref{eq:evenlow}. Take $\rho_0=4/3$ to obtain $\eta(F)$ for the entire extension. For each exponent below $4/3$ run the argument with $\rho_0=\rho$ separately. No bound uniform as $\rho\downarrow1$ is needed.

\subsection{Two finite-volume estimates for a nonzero field}
We finish the proof without invoking the convergence of $V_N$. Write $S=\sum_i z_i\sigma_i^1$. Conditional on the first replica, the disorder density is proportional to the product Gaussian density times $e^{\mathcal H_N(\sigma^1)}/Z_N$. Its negative log Hessian is at least the identity by convexity of $\log Z_N$ in the Gaussian variables. The gauge transformation multiplying each field by $\sigma_i^1$ and each bond by $\sigma_i^1\sigma_j^1$ makes the conditional law of $S$ independent of the spin label. Brascamp--Lieb \cite{BL} gives $\Var_*S\le N$.

As in Section~\ref{sec:three-gain}, two integrations by parts give
\[
 \Var_* S=N+h^2 N^2(W_N-L_N),\qquad
 \Cov_*(S,\langle R\rangle)=hN(V_N-L_N-2W_N).
\]
Indeed $\E_* S=hN(1-q_N)$ and $\E_* S^2=N+h^2N^2(1-2q_N-u_N+2A_N)$, with $A_N$ as in Section~\ref{sec:fluct}. The mixed moment equals $\E_* S R_{23}=hN(q_N+2A_N-3B_N)$. With $e=(Nh^2)^{-1}$ the variance bounds and Cauchy--Schwarz yield
\[
 0\le L_N-W_N\le e,\qquad
 (V_N-L_N-2W_N)^2\le eW_N .
\]
In particular $W_N-V_N/3\to0$ and $L_N-V_N/3\to0$ for every fixed $h>0$, proving \eqref{eq:fixedlow} by \eqref{eq:evenlow}. Also $V_N\le4L_N+e$ by $\sqrt{eW_N}\le W_N+e$.

For completeness, the high-temperature proof used in the formalization gives an independent sufficient condition. For a support $A$ put $\sigma_A=\prod_{i\in A}\sigma_i$, $C_{A,j}=\Cov_{\rm Gibbs}(\sigma_A,\sigma_j)$ and $U(A)=\sum_j\E C_{A,j}^2$. Maximize $U(A)/|A|$ over nonempty supports and call the maximum $M_0$. Fix a maximizing support and $i\in A$. For $j\notin A$, $C_{A,j}$ is odd under a flip of the incident row at $i$, including the site field. For an incident interaction $e$ with amplitude $b_e$, allowing $e=\{i\}$ and $b_e=h$, its derivative in the corresponding standard normal equals
\[
 b_e\left(C_{A\triangle e,j}-C_{A,j}\langle\sigma_e\rangle
                          -C_{e,j}\langle\sigma_A\rangle\right).
\]
Gaussian Poincar\'e in this row, using the bound one for $j\in A$, gives
\[
 U(A)\le |A|+3\sum_{e\ni i} b_e^2\big[U(A\triangle e)+U(A)+U(e)\big]
        \le |A|\big[1+12(\beta^2+h^2)M_0\big].
\]
Here $|A\triangle e|\le |A|$, $|e|\le2$ and $U(\varnothing)=0$. Taking singleton supports now gives
\[
 \chi_N\le M_0\le [1-12(\beta^2+h^2)]^{-1}
 \qquad\text{if }12(\beta^2+h^2)<1 .
\]
Thus $\beta_1=1/[4(1+F)]$ suffices for \eqref{eq:fixedhigh}, and $\beta_2$ may be taken at least $1/c_T$ for the relevant list. This completes the proof of Theorem~\ref{th:fixed}. \hfill$\square$

\section{Discussion}
The two criteria for order test different properties. At zero field a symmetric pair of sharp overlap values would already give a positive $u_\rho$. In a weak random field the disorder average of the thermal variance stays strictly positive by \eqref{eq:thirds}. Moreover the Gibbs mean itself has a strictly positive disorder variance. A useful consequence of \eqref{eq:thirds} is that the connected susceptibility is extensive throughout the weak-field phase. More precisely, $\chi_N/N$ and the disorder variance of the Gibbs mean have the same strictly positive limit. This identifies a directly measurable response without specifying the support of a limiting overlap distribution.

At $\rho=4/3$ one has $\alpha=1/3$, $b=2/3$ and both bounds on $s$ in \eqref{eq:range} equal two. With $M$ of order $L^2$, the gain, the cost of splitting the trial and the spatial error all have order $L^{-4/3}$. Their powers alone no longer decide the sign. The finite-band proof avoids this comparison. Its largest scale sets the width in \eqref{eq:bandwidth}. This gives no useful numerical estimate of the width and leaves open the maximal range of field order. The bound in \eqref{eq:evenlow} decays as $\beta$ grows, so it makes no assertion at zero temperature.

\section*{Acknowledgments}
The author thanks Fabrizio Durante for discussions on the use of AI in
science and for suggesting the use of Astra 6.3. The results were
obtained with the assistance of Astra 6.3 and checked with Claude Opus
5.5 Max. The manuscript text was generated using Astra 6.3. An autonomous Claude agent provided an additional check of the mathematical arguments. The author is responsible for the content of this work.

\paragraph{Formal verification and code availability.}
The window comparison, joint concavity of the ordinary quenched pressure in its variances and the zero-field transition for both models have been formalized in Lean~4. The zero-field theorems \texttt{dyson\_transition} and \texttt{kas\_transition} in the namespace \texttt{WindowSG} establish uniform low-temperature order and high-temperature decay, the latter for $\beta<1/2$ in the hierarchy and $8\beta^2 A_\rho\zeta(\rho)<1$ on the ring. The formalized comparison allows centered Gaussian site fields. The theorem \texttt{WindowSG.AT.field\_transition} in \texttt{FieldPhase.lean} proves \eqref{eq:fixedhigh}--\eqref{eq:fixedlow} for the physical models with no extra band or variance assumptions. The finite-volume lower bounds in \texttt{field\_low\_uniform} and the difference limits in \texttt{thirds\_asymptotic} are proved separately. The formal high-temperature criterion is $12(\beta^2+h^2)<1$. The sharper cavity bound of Proposition~\ref{prop:high}, the all-temperature continuity and convergence arguments, and the two-scale argument of Sections~\ref{sec:trial}--\ref{sec:split} lie outside this verification. The ordinary limits in \eqref{eq:thirds} use the convergence of $V_N$ in addition to the difference limits.

The formalization uses the Brascamp--Lieb inequality from D.~Chafa\"i's \href{https://github.com/djalilchafai/ginibre-poincare/tree/a1b2ba84e7dad8ba11b5c49a18b986a762a00a41}{\texttt{ginibre-poincare}} project (revision \texttt{a1b2ba84}). The Lean~4 formalization is available on Zenodo~\cite{franz_lean_zenodo}.

\clearpage\appendix

\section{Proof of the window comparison}\label{sec:grid}
The lower bound in \eqref{eq:comparison} follows by interpolating from the local placement to the global one. The derivative is $\lambda \E\langle Q_L-R^2\rangle_t/4\ge0$. For the upper bound we adapt the optimized interpolation and the conditional variance method of Aronow and Lopatto \cite{AL} to averages in a window. Here $\lambda$ is the variance parameter in Lemma~\ref{lem:block}, independently of any variance parameters in the main text. All interpolation symbols are local to this appendix. In particular $t$ is the interpolation parameter and $\Lambda_N$ denotes the set of sites. We allow independent centered site fields in $G$.
\subsection{An optimized interpolation in the full volume}
Both interpolations have $N$ spin coordinates. We index them by the window length $\ell=L$ or $\ell=N$ of their perturbation. Fix $G,\lambda$ as in Lemma~\ref{lem:block}. Use the same grid on both paths and choose the number of grid intervals $J\ge 2\lambda N$.
Let $q_i=i\delta$ for $0\le i\le J$, $\delta=1/J$. Let $\mu$ be a deterministic probability on the grid, $\mu_i=\mu(\{q_i\})$, $a(q)=\mu([0,q])$ and $a_i=a(q_i)$. Take $0\le t\le1$ and write $c=\lambda(1-t)$. The backward recursion and its normalized functional are
\begin{equation}\label{eq:functional}
\begin{aligned}
 U(1,x)&=\log\sum_s\exp\{G(s)+\sqrt{t\lambda}\,\X_\ell(s)+x\cdot s\},\\
 U(q_i,x)&=\frac1{a_i}\log\E_z\exp\{a_i U(q_{i+1},x+\sqrt{c\delta}\,z)\},\\
 F_{\ell,t}(\mu)&=\frac1N\E U(0,0)-\frac c2\int_0^1 q\,a(q)\dd q,\qquad
 f_\ell(t)=\min_\mu F_{\ell,t}(\mu).
\end{aligned}
\end{equation}
Here $z$ is a standard Gaussian vector in $\R^N$. At $a_i=0$ the second line means an ordinary expectation. The minimum exists by continuity on a finite simplex. At $t=1$ the functional equals $p(G+\sqrt\lambda \X_\ell)$ independently of $\mu$. The disorder average precedes minimization.

Thus, for every deterministic grid law $\mu$,
\begin{equation}\label{eq:endpoints}
 F_{L,0}(\mu)=F_{N,0}(\mu),\qquad f_L(0)=f_N(0),\qquad
 f_\ell(1)=p(G+\sqrt\lambda\,\X_\ell).
\end{equation}
The equality at zero uses the identical $N$-dimensional base and auxiliary field on the two paths. In particular it holds in the presence of bonds joining different windows.
\subsection{The normalized law and conditional covariances}

First draw $G,\X_\ell$ from their original law. Start at $x_0=0$. On a step $[q,v]$ with constant cumulative mass $a$ in its interior, draw $x_v=x_q+\sqrt{c(v-q)}\,z$ with density relative to standard Gaussian $z$ given by
\[
 \exp\{a[U(v,x_v)-U(q,x_q)]\}.
\]
The recursion normalizes each transition. Splitting a step leaves the joint law at the original nodes unchanged by Gaussian convolution and cancellation of the intermediate factors. This defines $U$ and the law at any finite set of additional times. At time one draw $S$ from the terminal Gibbs law. Expectation $\E$ now includes these draws. Let $\G_q$ contain the disorder and the field history through $q$, excluding $S$. Use subscript $q$ on expectation and covariance for conditioning on $\G_q$, and put
\[
 m_q=\nabla_xU(q,x_q),\quad H_q=\nabla_x^2U(q,x_q),\quad
 C_q=\Cov_q(S),\quad \Gamma(q)=N^{-1}\E |m_q|^2 .
\]
For a single step, two derivatives of the recursion and total covariance give
\begin{equation}\label{eq:rec}
\begin{aligned}
 m_q&=\E_q m_v=\E_q S,\\
 H_q&=\E_q H_v+a\,\Cov_q(m_v),\qquad
 C_q=\E_q C_v+\Cov_q(m_v).
\end{aligned}
\end{equation}
The first identity follows backwards from the terminal derivative. In particular $\Gamma$ is nondecreasing. By $H_1=C_1$, monotonicity of $a$ and backward induction,
\[
 0\preceq a(q)C_q\preceq H_q\preceq C_q\preceq NI .
\]
The last inequality uses $\tr C_q=N-|m_q|^2$. These bounds apply at any starting field.

All differentiations below are at fixed dimension and grid. The terminal log partition function has at most linear growth in its Gaussian arguments. In any fixed direction its first derivative is a Gibbs average of a bounded spin function. At subsequent steps the first derivative is a conditional mean, and the second derivative is a conditional mean plus a weighted conditional variance. These observations give bounds uniform in the arguments, with constants allowed here to depend on the coefficients. Gaussian integration and differentiation commute. At $a=0$ the logarithmic recursion extends smoothly by the expansion of the log moment generating function.

\subsection{Optimality on the grid}

Fix $t<1$ and a minimizer $\mu$. Call $q_i$ occupied if $\mu_i>0$. We first show that each occupied $q$ satisfies
\begin{equation}\label{eq:grid}
 |\Gamma(q)-q|\le\delta/2,\qquad
 \frac1\delta\int_q^{q+\delta}\Gamma(v)\dd v\le q+\delta/2\quad(q<1).
\end{equation}
For a step from $r$ to $s$ at height $a$, differentiate with respect to that height holding the upper endpoint function fixed. For $a>0$ the derivative at $x_r$ is
\[
 \frac{\E_r U(s,x_s)-U(r,x_r)}{a}
 =\frac c2\int_r^s\E_r |m_v|^2\dd v .
\]
To see the equality, the recursion on this step gives
$\partial_v U=-(c/2)(\Delta_x U+a|\nabla_x U|^2)$.
Writing $P_b$ for convolution with covariance $bI$, differentiate
$e^{-a U(r,x_r)}P_{c(v-r)}(e^{aU(v,\cdot)}U(v,\cdot))(x_r)$
in $v$. The result is $(ca/2)\E_r|m_v|^2$. Continuity gives the height derivative at zero as well.

Earlier steps propagate a first variation by conditional expectation. For a competing grid law $\widetilde\mu$ with cumulative function $\widetilde a$ it follows that
\begin{align*}
 \left.\frac{\mathrm d}{\mathrm d\theta}F_{\ell,t}((1-\theta)\mu+\theta\widetilde\mu)\right|_{0+}
 &=\frac c2\int_0^1(\Gamma(v)-v)(\widetilde a(v)-a(v))\dd v\\
 &=\frac c2\int g(q)(\widetilde\mu-\mu)(\mathrm dq),\qquad
 g(q)=\int_q^1(\Gamma(v)-v)\dd v .
\end{align*}
Moving an infinitesimal mass from an occupied node to any other node shows that $g$ attains its grid minimum at each occupied node. Comparing with the right neighbor gives the second inequality of \eqref{eq:grid}. The left neighbor gives a lower bound $q-\delta/2$ on the average of $\Gamma$ to the left. Monotonicity gives the first inequality. At an occupied endpoint $0$ use just $\Gamma(0)\ge0$ and the upper bound from the right. At an occupied endpoint $1$ use $\Gamma(1)\le1$ and the lower bound from the left. In particular a quenched site field may give $\Gamma(0)>0$ without changing the argument.

\subsection{Local response from a global trace bound}\label{sec:trace}
At a minimizing profile for the window path ($\ell=L$), we claim
$\E\tr H_q^2\le3N/c$ at every occupied $q$ when $t<1$.
For $q<1$, put $v=q+h$ with $0<h\le\delta$, $\sigma=\sqrt{ch}$ and $a=a(q)$. The standardized step $z=(x_v-x_q)/\sigma$ has conditional density proportional to
$\exp\{-|z|^2/2+aU(v,x_q+\sigma z)\}$. Integration by parts gives
\[
 \E_q[z_j f]=\E_q[\partial_j f]+a\sigma\E_q[(m_v)_j f].
\]
Taking $f=1,(m_v)_i,z_i$ in turn and using \eqref{eq:rec} yields
\[
 \E_q z=a\sigma m_q,\quad
 \Cov_q(m_v,z)=\sigma H_q,\quad
 \Cov_q(z)=I+a\sigma^2H_q.
\]
Along a unit eigenvector of $H_q$ with eigenvalue $\nu$, conditional Cauchy--Schwarz bounds the variance of the corresponding component of $m_v$ below by
$\sigma^2\nu^2/(1+a\sigma^2\nu)$. Summing over the eigenvectors gives
\[
 \Gamma(q+h)-\Gamma(q)=\frac{\E|m_v-m_q|^2}{N}
 \ge\frac{ch}{N(1+cN\delta)}\E\tr H_q^2 .
\]
The left side averaged over $0<h<\delta$ is at most $\delta$ by \eqref{eq:grid}, and at most $\delta/2$ at zero. Thus $\E\tr H_q^2\le2(1+cN\delta)N/c\le3N/c$. At an occupied terminal node,
$\E\tr H_1^2\le N^2(1-\Gamma(1))\le N^2\delta/2\le N/(4c)$.

Fix a window $B=B_{x,L}$. Let $P_B:\R^N\to\R^L$ restrict a vector to $B$ and set
\[
 m_{q,B}=P_Bm_q,\qquad H_{q,B}=P_BH_qP_B^\mathsf T,\qquad
 C_{q,B}=P_BC_qP_B^\mathsf T.
\]
For every deterministic profile the joint law of the bonds, fields and spins is invariant under the group in Lemma~\ref{lem:block}. Each group element permutes the Gaussian window copies in \eqref{eq:process} as well as the field coordinates, and each normalized transition commutes with this permutation. Consequently
\begin{equation}\label{eq:projection}
 \frac1L\E|m_{q,B}|^2=\Gamma(q),\qquad
 \E\tr H_{q,B}^2
 \le \sum_{i\in B}\sum_{j\in\Lambda_N}\E(H_q)_{ij}^2
 =\frac LN\E\tr H_q^2 .
\end{equation}
Restriction preserves $a(q)C_{q,B}\preceq H_{q,B}\preceq C_{q,B}$. For $a=a(q)>0$, taking the trace of $H_{q,B}-aC_{q,B}$ against each positive semidefinite matrix gives
\[
 a^2\tr C_{q,B}^2\le a\tr(H_{q,B} C_{q,B})\le\tr H_{q,B}^2 .
\]
Thus at each occupied node
\begin{equation}\label{eq:trace}
 \E\tr H_{q,B}^2\le\frac{3L}c,\qquad
 \E\tr C_{q,B}^2\le\frac{3L}{c\,a(q)^2},\qquad
 \E\tr(H_{q,B}C_{q,B})\le\frac{3L}{c\,a(q)} .
\end{equation}
Here $a(q)$ includes the mass at $q$. The trace inequalities only use positivity after restriction and require no sign condition on individual matrix entries.

\subsection{Replica pairs at a grid node}\label{sec:var}
At any grid node $q$, let $S^1,S^2$ be two independent continuations conditional on $\G_q$. They share the disorder and the field through $q$. The future field increments and the terminal spin draws of the two continuations are conditionally independent. Write
\[
 R_{x,\ell;q}=\frac1\ell\sum_{j\in B_{x,\ell}}S_j^1S_j^2,\qquad
 \frac1N\sum_x\E R_{x,\ell;q}=\Gamma(q).
\]
The second identity follows by counting the $\ell$ occurrences of each site and using \eqref{eq:rec}. By transitivity on windows each term in the average has the same expectation.

\paragraph{Derivative at a fixed profile.}
For every deterministic grid law and $0<t<1$ we have
\begin{equation}\label{eq:derivative}
 \partial_t F_{\ell,t}(\mu)=-\frac{\lambda}{4}\D_{\ell,t}(\mu),\qquad
 \D_{\ell,t}(\mu)=\int\frac1N\sum_x\E(R_{x,\ell;q}-q)^2\,\mu(\mathrm dq).
\end{equation}
The square is taken separately in each window. To verify this identity we compute the three contributions to \eqref{eq:functional}.
\paragraph{The Gaussian bond perturbation.}
Add $y b(s)$ to the terminal exponent and put $b_q=\E_q b(S)$. Differentiation twice at $y=0$ gives
\begin{align*}
 \partial_y^2U(0,0)
 &=\E_0[b(S)^2-b_1^2]
   +\sum_{i=0}^{J-1}a_i\E_0[b_{q_{i+1}}^2-b_{q_i}^2]\\
 &=\E_0[b(S)^2]-\int\E_0[b_q^2]\,\mu(\mathrm dq).
\end{align*}
Indeed step $i$ adds $a_i$ times the conditional variance of the next derivative. For $\X_\ell=\sum_j \xi_j b^j$, sum this identity over the independent coordinates and use $\sum_j b^j(s)b^j(s')=\frac12\sum_x R_{x,\ell}(s,s')^2$. The conditional squares are evaluated with the two continuations above. Gaussian integration by parts in the perturbation alone gives
\[
 \frac\lambda4\left(1-\int\frac1N\sum_x\E R_{x,\ell;q}^2\,\mu(\mathrm dq)\right).
\]
The overlaps are generally dependent. The absence of cross terms follows from the independence of the Gaussian copies in \eqref{eq:process}.
\paragraph{The auxiliary field.}
Write $h(q)=\E\tr H_q/N$. Differentiating the Gaussian variance of step $i$ with respect to $c$ gives
$\delta[h(q_{i+1})+a_i\Gamma(q_{i+1})]/2$ after propagation to the initial point and division by $N$. This follows from
$\Delta_x e^{aU}=a e^{aU}(\Delta_xU+a|\nabla_x U|^2)$
and continuity at $a=0$. By \eqref{eq:rec},
\[
 h(q_{i+1})+a_i\Gamma(q_{i+1})
 =h(q_i)+a_i\Gamma(q_i)=1-\sum_{j>i}\mu_j\Gamma(q_j).
\]
The last equality telescopes backwards from $h(1)+\Gamma(1)=1$ and includes the jump at $1$. Summing the steps and using $\mathrm dc/\mathrm dt=-\lambda$ gives
$-\lambda(1-\int q\Gamma(q)\,\mu(\mathrm dq))/2$.

\paragraph{The explicit integral.}
Its contribution is $\lambda(1-\int q^2\,\mu(\mathrm dq))/4$. Adding the three terms proves \eqref{eq:derivative}.

\subsection{A projected Brascamp--Lieb inequality}\label{sec:bl}
On the path $\ell=L$ fix one window $B$ as in \eqref{eq:projection}. Following the variance argument of \cite[Sec.~2.4]{AL}, define
\[
 S_B=P_B S,\qquad
 Y_q=\frac{S_B\cdot m_{q,B}-|m_{q,B}|^2/2}{L},\qquad
 Z_k=\int k(q)Y_q\,\mu(\mathrm dq),
\]
where $k$ is any deterministic real function on the grid. We claim
\begin{equation}\label{eq:BL}
 \Var Z_k\le L^{-2}\int k(q)^2\,\E\tr(H_{q,B} C_{q,B})\,\mu(\mathrm dq).
\end{equation}
The observable is local in its spin coordinates. Its dependence on all bonds and fields must be retained, since conditioning on the bonds alone could leave the variance of a conditional mean uncontrolled.
\paragraph{The conditional density.}
Collect all standard Gaussian coordinates of $G$ (including the quenched site fields), $\X_L$ and the reference field increments into $z\in\R^D$. In these coordinates $x_{q_i}=\sqrt{c\delta}\sum_{l\le i}z_l^{\rm field}$, with field increments indexed from $1$. Thus
$\ell_s(z)=G(s)+\sqrt{t\lambda}\,\X_L(s)+x_1\cdot s$ is affine in $z$.
Write $U_i(z)=U(q_i,x_{q_i})$. For fixed $s$ the transition weights and the terminal Gibbs weight telescope as
\[
 \ell_s-U_J+\sum_{i=0}^{J-1}a_i(U_{i+1}-U_i)
 =\ell_s-\sum_{i=0}^J\mu_i U_i .
\]
In particular the coefficients at the endpoints are $-a_0$ and $a_{J-1}-1$. The density of $z$ given $S=s$ is proportional to $e^{-V_s(z)}$, with
\begin{equation}\label{eq:density}
 V_s(z)=\half|z|^2-\ell_s(z)+\sum_i\mu_i U_i(z).
\end{equation}
At fixed disorder, summing over $s$ and integrating out successive field increments in reverse order gives one. The marginal of the disorder in this joint law is exactly the one used in \eqref{eq:derivative}.

\paragraph{Joint convexity and restriction.}
Here $D$ counts all reference coordinates in $z$. For $y\in\R^L$ set
$F_i(z,y)=U(q_i,x_{q_i}+P_B^\mathsf T y)$, retaining the bond dependence of $U$. The terminal function is the logarithm of a sum of exponentials of affine functions. H\"older's inequality preserves joint convexity under the recursion with positive height, and ordinary averaging does so at zero height. At $y=0$ write
\[
 A_i=\nabla_z^2 U_i,\qquad B_i=\partial_z m_{q_i,B},\qquad H_i^B=H_{q_i,B}.
\]
Thus $B_i$ is an $L$ by $D$ matrix and
\[
 \nabla^2 F_i=
 \begin{pmatrix}A_i&B_i^\mathsf T\\ B_i&H_i^B\end{pmatrix}\succeq0,
 \qquad D_s:=\nabla_z^2 V_s=I_D+\sum_i\mu_i A_i\succeq I_D.
\]
For fixed $S=s$ let $w_i=P_Bs-m_{q_i,B}$ and $k_i=k(q_i)$. Differentiation of $Y_{q_i}$ gives
\[
 b=L\nabla_z Z_k=\sum_i\mu_i k_i B_i^\mathsf T w_i,\qquad
 T_s=\sum_i\mu_i k_i^2 w_i^\mathsf T H_i^B w_i .
\]
For every $\xi\in\R^D$,
\[
 \xi^\mathsf T D_s\xi+2\xi^\mathsf T b+T_s
 =|\xi|^2+\sum_i\mu_i
 \binom{\xi}{k_iw_i}^{\!\mathsf T}\nabla^2 F_i\binom{\xi}{k_iw_i}\ge0 .
\]
Choosing $\xi=-D_s^{-1}b$ gives $b^\mathsf T D_s^{-1}b\le T_s$. The common vector $\xi$ keeps all cross terms between nodes, even for signed weights. Brascamp--Lieb \cite[Proposition~10.1]{SW} applied to \eqref{eq:density} yields
\[
 L^2\Var(Z_k\mid S=s)
 \le\E[b^\mathsf T D_s^{-1}b\mid S=s]\le\E[T_s\mid S=s].
\]
The potential is smooth and uniformly convex. At fixed dimension all spin features are bounded, so the derivatives used here are square integrable.

\paragraph{Removing the conditioning.}
For signs $\eta_j\in\{-1,1\}$, multiply $S_j$, the quenched Gaussian site field at $j$ and every auxiliary field increment there by $\eta_j$. Multiply each Gaussian bond coordinate on the pair $j,l$, including every copy in a window, by $\eta_j\eta_l$. Leave the Gaussian constants fixed. The reference law is invariant, the normalized transitions transform equivariantly, and $m_q$ transforms like $S$. Thus $Z_k$ is unchanged. The action is transitive on full terminal configurations, so $\E[Z_k\mid S]$ is constant. The total variance formula and the conditional inequality above imply $L^2\Var Z_k\le\E T_S$. Since
$\E_{q_i}[w_iw_i^\mathsf T]=C_{q_i,B}$, conditioning each summand of $T_S$ on $\G_{q_i}$ proves \eqref{eq:BL}.

Site transitivity entered \eqref{eq:projection}. The sign symmetry used here is a separate property of the independent centered bonds and site fields. Translation invariance of a general correlated Gaussian array would not suffice for this argument.

\subsection{Reduction to a local variance}\label{sec:finish}
For the rest of this section take $\ell=L$, fix a minimizing profile at $t<1$, and put $M=cL$. To simplify notation, from here through the one-sided estimates we write $S,m_q,C_q,H_q$ for their restrictions to one fixed window $B$, and $R_q$ for its overlap at branching level $q$. All conditional expectations still use the full filtration. In particular
\[
 \E R_q=\Gamma(q),\qquad \D_{L,t}(\mu)=\int \E(R_q-q)^2\,\mu(\mathrm dq)
\]
by window transitivity. Conditional independence of the two continuations gives
\begin{align*}
 \E(R_q-q)^2
 &=L^{-2}\E[\tr C_q^2+2m_q^\mathsf T C_qm_q]
   +\Var(|m_q|^2/L)+(\Gamma(q)-q)^2,\\
 \Var Y_q&=L^{-2}\E[m_q^\mathsf T C_qm_q]+\tfrac14\Var(|m_q|^2/L).
\end{align*}
Indeed $\E_q R_q^2=L^{-2}\tr[(C_q+m_qm_q^\mathsf T)^2]$ and
$\E_qY_q=|m_q|^2/(2L)$. It follows at every occupied node that
\begin{equation}\label{eq:decomp}
 \E(R_q-q)^2\le L^{-2}\E\tr C_q^2+4\Var Y_q+\delta^2/4 .
\end{equation}

\subsection{A square-root bound by one-sided averages}\label{sec:sharp}
Use the preceding window notation, with $M=L\lambda(1-t)\ge1$ and the same minimizing profile. We prove $\D_{L,t}\le 8192 M^{-1/2}$. The key input is the sign of the quadratic term in the increment of $Y_q$.
We adapt the one-sided estimates of \cite[Sec.~3]{AL}. The finite grid permits averages which include the atom being estimated. We will use the monotonicity of the deterministic mean $\E Y_q=\Gamma(q)/2$ and a one-sided comparison of the random variables themselves.

Discard the nodes with $a(q)<M^{-1/2}$ at a cost at most $4M^{-1/2}$ in $\D_{L,t}$. Group the remaining occupied nodes into bands
\[
 u\le a(q)<2u,\qquad u=2^jM^{-1/2},\qquad j\ge0,\quad u\le1 .
\]
Each band has mass at most $2u$, even if an atom crosses its lower boundary. Its integrated trace term in \eqref{eq:decomp} is at most $6/(Mu)$. Within this band partition the $q$-axis into at most $2/h$ intervals of length at most $h=2^{-2j/3}$. Assign boundary nodes only once and write $I$ for the nodes in one such interval and band. Put $H=h+\delta\le3h/2$, using $2^j\le\sqrt M$, $h\ge M^{-1/3}$ and $\delta\le1/(2M)$.

\paragraph{A signed increment.}
For $q\le v$ in $I$, write
\[
 Y_v-Y_q=N_{qv}+\frac{|m_v-m_q|^2}{2L},\qquad
 N_{qv}=\frac{(S-m_v)\cdot(m_v-m_q)}L .
\]
The residual has conditional mean zero given $\G_v$. Also,
\begin{align*}
 \E N_{qv}^2
 &=L^{-2}\E[(m_v-m_q)^\mathsf T C_v(m_v-m_q)]\\
 &\le\left(\frac{\E\tr C_v^2}{L^2}\right)^{1/2}
       \left(\frac{\E|m_v-m_q|^4}{L^2}\right)^{1/2}
 \le\frac{2\sqrt{3H}}{u\sqrt M}=:K .
\end{align*}
For the last inequality, $|m_v-m_q|^2\le4L$ and
$\E|m_v-m_q|^2/L=\Gamma(v)-\Gamma(q)\le H$. Put $Z_q=Y_q-\E Y_q$.
Dropping the nonnegative quadratic term gives
\[
 Z_q\le Z_v-N_{qv}+H/2\quad(v\ge q),\qquad
 -Z_q\le -Z_v-N_{vq}+H/2\quad(v\le q).
\]

\paragraph{Inclusive averages.}
Let $b_+(q)$ and $b_-(q)$ be the masses in $I$ at and to the right, or at and to the left, of $q$, respectively. Both are positive. Denote the corresponding normalized averages of $Z_v$ by $\overline Z_+(q),\overline Z_-(q)$. Equation \eqref{eq:BL} and the trace bound give
\[
 \E\overline Z_\pm(q)^2\le \min\{1,e/b_\pm(q)\},\qquad e=3/(Mu).
\]
The bound by one follows because $Y_q\in[-3/2,1/2]$. Average the two inequalities for $Z_q$ on their respective sides before taking positive parts. Jensen's inequality bounds the second moment of each averaged residual by $K$. Using $(x+y+z)^2\le3(x^2+y^2+z^2)$ for the positive and negative parts, we obtain
\[
 \Var Y_q\le3\sum_{\pm}\left(\min\{1,e/b_\pm(q)\}+K+H^2/4\right).
\]

\paragraph{Summation without an atom-size assumption.}
In either ordering of the nodes in $I$, the inclusive masses are right endpoints of adjacent intervals of lengths $\mu(\{q\})$ on the mass axis. The integrand below is decreasing. Thus, writing $\log^+ x=\max\{0,\log x\}$,
\[
 \sum_{q\in I}\mu(\{q\})\min\{1,e/b_\pm(q)\}
 \le\int_0^{2u}\min\{1,e/x\}\dd x
 \le e[1+\log^+(2u/e)]\le e(1+j\log4).
\]
There are at most $2/h$ intervals, and the band mass is at most $2u$. Its integrated variance is bounded by
\[
 6\left[\frac{2e}{h}(1+j\log4)+2u(K+H^2/4)\right]
 \le (108+54j) M^{-1/2}2^{-j/3}.
\]
Indeed $(Muh)^{-1}=uh^2=M^{-1/2}2^{-j/3}$, $uK\le5\sqrt{h/M}$, $H^2/4\le h^2$ and $\log4<3/2$. Since $2^{-1/3}<4/5$, the integrated variance summed over the bands is at most $1620M^{-1/2}$. The trace terms sum to at most $12M^{-1/2}$. Including the discarded mass, the factor four and the grid error in \eqref{eq:decomp}, we obtain
\[
 \D_{L,t}\le (4+12+4\cdot1620+1/4)M^{-1/2}\le8192M^{-1/2}.
\]

\subsection{Integration and endpoints}
The same bound on $\D_{L,t}$ holds for $0<M<1$, since $\D_{L,t}\le4$. For each fixed $\mu$, the functional $F_{\ell,t}(\mu)$ is continuous up to the endpoints. Its derivative lies in $[-\lambda,0]$ by \eqref{eq:derivative}. The minimum is therefore nonincreasing and $\lambda$-Lipschitz. At any interior point of differentiability of $f_L$ and any optimizer $\mu_t$, the function $s\mapsto F_{L,s}(\mu_t)-f_L(s)$ attains a minimum of zero at $s=t$. Hence $f_L'(t)=\partial_t F_{L,t}(\mu_t)$ almost everywhere. No derivative of the minimizing profile is required.

Using \eqref{eq:endpoints}, the monotonicity of $f_N$, and the estimate above, we get
\begin{align*}
 p(G+\sqrt\lambda\,\X_N)-p(G+\sqrt\lambda\,\X_L)
 &=f_N(1)-f_L(1)\le f_L(0)-f_L(1)\\
 &\le \frac{8192\lambda}{4}\int_0^1[L\lambda(1-t)]^{-1/2}\dd t
 =4096\sqrt{\lambda/L}.
\end{align*}
This proves \eqref{eq:comparison}. The grid may depend on $N$ and $\lambda$. The pressure at $t=1$ is exact on every grid, so no limiting exchange with optimization is needed.

\end{document}